%% file: main.tex
\documentclass[a4paper,12pt]{article}
\usepackage[nocompress,noadjust]{cite}
\input{notations}

\usetikzlibrary{arrows.meta,calc}

\title{Patchwise Adaptivity for Full-Potential Electronic Structure Calculations: A Discontinuous Galerkin Isogeometric Method}
\author{%
\setcounter{footnote}{1}%
Baowei Lai\thanks{{\it baoweilai@mail.bnu.edu.cn}.
Faculty of Arts and Sciences, Beijing Normal University,
Zhuhai 519087, Guangdong, China.}~~and
\setcounter{footnote}{0}%
Xiaoxu Li\thanks{Corresponding author.
{\it xiaoxuli@bnu.edu.cn}.
Faculty of Arts and Sciences, Beijing Normal University,
Zhuhai 519087, Guangdong, China.}
}
\date{}

\begin{document}

\maketitle
\begin{abstract}

In full-potential Kohn-Sham calculations, electronic orbitals require fine spatial resolution near the nuclei but are smooth over much of the surrounding domain. High-degree B-splines can efficiently approximate the orbitals in these smooth regions, yet the tensor-product structure of standard spline spaces makes it difficult to confine refinement to a small region around a nucleus. In this work, we develop an adaptive discontinuous Galerkin isogeometric method (ADG-IGA) for local refinement within spline patches. A residual indicator identifies regions where the computed orbitals need higher resolution. Each marked region becomes a separate patch with a finer grid, while the surrounding mesh remains unchanged. By enforcing continuity weakly across patch interfaces, the DG formulation gives us the flexibility to refine these regions without requiring matching grids on neighboring patches. Because the resulting spaces are nested, we can transfer the computed orbitals exactly to the refined space and use them to initialize the eigensolver. To further accelerate convergence, we introduce a new trace-interior preconditioner that treats patch interiors independently and interface unknowns jointly. 
Numerical experiments on LiH, methane, and benzene demonstrate that ADG-IGA concentrates refinement near the nuclei and that higher-degree splines yield more accurate total energies at comparable numbers of degrees of freedom.

\end{abstract}

\vspace{0.5cm}
\textbf{Keywords:} Full-potential electronic structure calculations, isogeometric analysis, B-spline, discontinuous Galerkin method, adaptive refinement

\section{Introduction}

Electronic structure calculations are fundamental to understanding the physical and chemical properties of atoms, molecules, and materials~\cite{martin05,saad2010numerical}.
One widely used approach is Kohn-Sham density functional theory (DFT)~\cite{hohenberg1964inhomogeneous,kohn1965self}, in which ground-state calculations lead to a nonlinear eigenvalue problem for the single-particle orbitals~\cite{lin2019numerical}.
Full-potential calculations retain the nuclear Coulomb singularities that are smoothed out in pseudopotential approximations~\cite{martin05}.
As a result, the orbitals can exhibit cusps at the nuclei while remaining smooth away from them~\cite{kato1957eigenfunctions}.
Resolving these cusps on a uniform mesh would require small elements throughout the whole domain.
This motivates adaptive discretizations that concentrate resolution near the nuclei.

Adaptive finite element methods have been successfully applied to the Kohn-Sham equations and provide rigorous error control~\cite{bao2012adaptive,chen2014adaptive}.
Conventional Lagrange finite element spaces enforce only $C^0$ continuity across element boundaries, even at high polynomial degrees.
Away from the nuclei, where the orbitals are smooth, spline spaces that combine high polynomial degree with higher interelement continuity are a natural choice~\cite{cottrell2007refinement}.
Such spaces form the basis of isogeometric analysis (IGA), introduced by Hughes et al.~\cite{hughes2005isogeometric}, and have been used successfully in electronic structure calculations~\cite{cimrman2018isogeometric,temizer2020nurbs}.
In a standard tensor-product patch, however, refining a single mesh interval in one coordinate direction subdivides all cells that share that interval, including cells far from the nucleus of interest~\cite{vuong2011hierarchical}.
The challenge is therefore to confine refinement to the vicinity of each nucleus while retaining the computational advantages of tensor-product spline spaces.

Three broad classes of methods have been developed to address this challenge.
The first is based on hierarchical B-splines, which replace selected coarse basis functions with finer ones drawn from nested tensor-product spline spaces~\cite{vuong2011hierarchical}.
Truncated hierarchical B-splines (THB-splines) reduce the overlap between levels by truncating the coarse basis functions that remain active~\cite{giannelli2012thb}.
This approach has also been applied to adaptive full-potential electronic structure calculations~\cite{wang2025hierarchical}.
Although each refinement level is built from a tensor-product spline space, the resulting hierarchical basis no longer has a tensor-product structure over the entire patch~\cite{giust2022weighted}.
Even after truncation, coarse and fine basis functions can overlap on the same cell, so matrix assembly must account for couplings between refinement levels~\cite{giannelli2012thb,hennig2017adaptive}.

Methods in the second class allow mesh lines to terminate at T-junctions inside a patch, so refinement can be confined to part of the patch.
Examples include analysis-suitable T-splines~\cite{scott2012local} and locally refined (LR) B-splines~\cite{johannessen2014lr}.
For T-splines, refinement must preserve the mesh conditions that ensure analysis-suitability and hence linear independence~\cite{morgenstern2016globally}.
For LR B-splines, suitable restrictions on the placement and extent of new mesh lines guarantee local linear independence~\cite{patrizi2020adaptive}.
Multi-patch extensions of the first two classes include conforming constructions for hierarchical splines~\cite{bracco2023adaptive,bracco2023phasefield} and weak coupling of LR B-spline patches by Nitsche's method~\cite{gu2018adaptive}.
In these constructions, refinement takes place within patches of a fixed partition.

The third class adapts the patch partition itself while retaining a tensor-product spline space on each patch.
Multi-resolution isogeometric analysis (MR-IGA) follows this approach and uses nested trace spaces to maintain continuity across nonmatching patch interfaces~\cite{takacs2025multiresolution,takacs2026ieti}.
Its error indicator marks entire patches, each of which is refined dyadically and then split at the midpoints of its parameter intervals.
This motivates a more flexible strategy in which the error indicator also determines the boundaries of the new, finer patches.

Trimming provides a natural way to extract a marked subregion from its parent patch while retaining the underlying tensor-product grid~\cite{marussig2018review}.
In CAD-based analysis, trimming boundaries can cut through mesh cells, and small cut cells may require stabilization or extension techniques~\cite{buffa2020minimal,burman2023extension}.
Trimmed patches can be coupled weakly, as in the Nitsche formulation for overlapping patches in~\cite{antolin2021overlapping}.
In our refinement strategy, trimming follows existing cell boundaries, so the new patches consist of whole cells.
Refining these patches can produce nonmatching grids at the new interfaces, which can be coupled by a discontinuous Galerkin (DG) formulation~\cite{langer2015analysis,li2019dg}.
Such DG coupling has been used in full-potential electronic structure calculations, with the patch partition specified before the computation~\cite{lai2026hybrid,li2025dgiga}.
To adapt the partition during refinement, we need a way to use the computed orbitals to identify which subregions should become finer patches.

In this paper, we propose an adaptive discontinuous Galerkin isogeometric (ADG-IGA) method for full-potential Kohn-Sham calculations with homogeneous Dirichlet boundary conditions.
At each adaptive step, we evaluate a residual indicator for each B-spline support and apply D\"orfler marking~\cite{dorfler1996convergent} to select supports for refinement.
Within each marked patch, we trim out the union of the selected supports along existing knot lines, a procedure we call \emph{knot line trimming}.
We replace the extracted regions with finer patches, while the remainder of each parent patch retains its original knot vectors.
Finally, we couple neighboring patches using the symmetric interior penalty Galerkin (SIPG) formulation~\cite{arnold2002unified}.

The main contributions of this work are threefold.
First, we develop a local patch replacement strategy and show that the discrete spaces remain nested as the patch partition evolves, enabling exact orbital transfer by knot insertion.
The patchwise structure also allows reuse of cell and interface contributions unaffected by refinement.
Second, we construct residual indicators for the DG eigenvalue problem by distributing cell and face residual contributions among the B-spline supports while preserving the total estimator.
The marked supports then directly define the regions for patch replacement.
Third, to address the ill-conditioning associated with multiple mesh scales and SIPG penalty terms~\cite{castillo2002performance}, we develop a trace-interior symmetric block Gauss-Seidel (TI-SGS) preconditioner.
Each application uses independent solves on the patch interiors and a single solve for all interface unknowns, with the block updates accounting for the coupling between interiors and interfaces.
In our numerical experiments, TI-SGS significantly accelerates the iterative eigensolver.
More broadly, the parameter-domain construction developed here for B-spline patches establishes a geometric foundation for extending patchwise adaptivity to complex geometries represented by NURBS patches.

The remainder of this paper is organized as follows. Section~\ref{sec:dg-iga-discretization} introduces knot line trimming and the multi-patch DG-IGA discretization with B-splines. Section~\ref{sec:adaptive-refinement} presents the adaptive refinement procedure. In Section~\ref{sec:trace-interior-preconditioning}, we construct a preconditioner to improve the convergence of iterative eigensolvers. Numerical experiments are reported in Section~\ref{sec:numerical-results} to demonstrate the accuracy and efficiency of the proposed method. Finally, concluding remarks are given in Section~\ref{sec:conclusions}, and the implementation details of matrix assembly and coefficient transfer are presented in Appendices~\ref{subsec:matrix-assembly} and~\ref{app:coefficient-transfer}, respectively.

\section{Multi-patch DG-IGA with trimming}
\label{sec:dg-iga-discretization}
In this section, we give the Schr\"odinger eigenvalue problem and introduce the B-spline ingredients of the discretization. We then construct the multi-patch decomposition through knot line trimming and couple the patches by the DG method. 

\subsection{Schr\"odinger eigenvalue problem}
For an isolated molecular system, the eigenfunctions of the Schr\"odinger operator decay exponentially away from the nuclei~\cite{agmon1982lectures}. Therefore, we consider the following eigenvalue problem restricted to a bounded domain~$\Omega\subset\mathbb R^3$ with homogeneous Dirichlet boundary conditions

\[
\left\{
\begin{aligned}
\Big(-\dfrac12\Delta + V\Big)u &= \lambda u
&\qquad& \text{in }\Omega,\\
u &= 0
&& \text{on }\partial\Omega
\end{aligned}
\right.
\]
with the potential
\begin{equation}
V(\mathbf r)
=
V_0(\mathbf r)
-
\sum_{a=1}^{N_A}
\frac{Z_a}{|\mathbf r-\mathbf R_a|}.
\label{eq:model-potential}
\end{equation}
Here $N_A$ is the number of nuclei with charges $Z_a>0$ and positions $\mathbf R_a\in\Omega$.
The regular part $V_0$ is a real function in $L^\infty(\Omega)\cap C^\infty(\Omega\setminus\{\mathbf R_1,\ldots,\mathbf R_{N_A}\})$.

We use the standard Sobolev spaces $L^2(\Omega)$, $H^1(\Omega)$ and $H_0^1(\Omega)=\{v\in H^1(\Omega):v|_{\partial\Omega}=0\}$.  The variational formulation is to find $\lambda\in\mathbb R$
and $u\in H_0^1(\Omega)$ such that $\|u\|_{L^2(\Omega)}=1$ and
\begin{equation}
a(u,v)=\lambda(u,v)
\qquad
\forall\,v\in H_0^1(\Omega),
\label{eq:continuous-eigenproblem}
\end{equation}
where the bilinear form is given by
\[
a(u,v)
=
\frac12\int_\Omega
\nabla u\cdot\nabla v\,\mathrm d\mathbf r
+
\int_\Omega Vuv\,\mathrm d\mathbf r.
\]
We order the eigenvalues of~\eqref{eq:continuous-eigenproblem} as
$\lambda_1\le\lambda_2\le\cdots$, counting multiplicities.
The first $N_{\rm occ}$ eigenpairs describe the occupied states.
We assume a spectral gap between the occupied and unoccupied states, i.e. $\displaystyle \lambda_{N_{\rm occ}} < \lambda_{N_{\rm occ}+1}$.

The Coulomb singularity in the potential directly affects the regularity of the eigenfunctions. It has been shown that the eigenfunctions are smooth away from the nuclei~\cite{fournais2002smooth}, while the singular term $-Z_a/|\mathbf r - \mathbf R_a|$ induces a cusp at the nuclei, limiting the regularity of eigenfunctions to $H^{5/2-\varepsilon}$ near $\mathbf R_a$ for any $\varepsilon > 0$~\cite{maday2019regularity}. By decomposing the domain into patches coupled weakly across their boundaries, one can assign the resolution in each region independently~\cite{li2025dgiga}. The B-spline approximation used in each patch is described in the following subsections.

\subsection{B-spline approximation}
\label{sec:bsplines}
For a spline degree $p\ge1$, we consider a knot vector $\Xi$ on $[0,1]$ with $n+p+1$ knots of the form
\[
\Xi=\{
\underbrace{0,\ldots,0}_{p+1},
\xi_{p+2},\ldots,\xi_n,
\underbrace{1,\ldots,1}_{p+1}\},
\]
where the knots form a nondecreasing sequence and the interior knots are simple, that is, $0<\xi_{p+2}<\cdots<\xi_n<1$. The $n$ univariate B-spline basis functions associated with $\Xi$ are defined by the Cox-de Boor recursion~\cite{hughes2005isogeometric}, starting from
\[
B_{i,0}(\xi) = \begin{cases} 1, & \xi_i \le \xi < \xi_{i+1}, \\ 0, & \text{otherwise}, \end{cases}
\]
and proceeding by
\[
B_{i,k}(\xi) = \frac{\xi - \xi_i}{\xi_{i+k} - \xi_i} B_{i,k-1}(\xi) + \frac{\xi_{i+k+1} - \xi}{\xi_{i+k+1} - \xi_{i+1}} B_{i+1,k-1}(\xi), \quad k = 1, \ldots, p,
\]
where fractions with zero denominators are taken to be zero.
Since the interior knots are simple, each $B_{i,p}$ is $C^{p-1}$-continuous across every interior knot. In addition, $B_{i,p}$ is nonnegative and supported in $[\xi_i,\xi_{i+p+1}]$~\cite{schumaker2007spline}. These basis functions generate the univariate spline space $S_p(\Xi)=\operatorname{span}\{B_{i,p}\}_{i=1}^{n}$.

Next, we extend this construction to the parametric domain $\widehat\Omega=(0,1)^3$ by taking tensor products. For simplicity, we use the same spline degree $p$ in all coordinate directions. In direction $q=1,2,3$, we choose a knot vector
$\Xi_q=\{\xi^{(q)}_i\}_{i=1}^{n_q+p+1}$ and write
$\bm\Xi=(\Xi_1,\Xi_2,\Xi_3)$.
The tensor product B-spline basis functions are then defined by
\[
B_{\boldsymbol\alpha,p}(\boldsymbol\xi)
=
\prod_{q=1}^{3}B^{(q)}_{\alpha_q,p}(\xi_q),
\qquad \boldsymbol\alpha\in\mathcal I,
\]
where $B^{(q)}_{\alpha_q,p}$ is the univariate basis associated with
$\Xi_q$ and
$\mathcal I=\{\boldsymbol\alpha\in\mathbb N^3:
1\le\alpha_q\le n_q\}$.
They span the tensor product spline space
\[
S_p(\bm\Xi)
=
\operatorname{span}
\{B_{\boldsymbol\alpha,p}:
\boldsymbol\alpha\in\mathcal I\}.
\]
The distinct knots of $\bm\Xi$ partition $\widehat\Omega$ into  boxes, forming a
\emph{knot-cell mesh} $\widehat{\mathcal Q}_{\bm\Xi}$.
For any $\widehat Q\in\widehat{\mathcal Q}_{\bm\Xi}$, we define
$h_{\widehat Q}=\operatorname{diam}(\widehat Q)$ and the global mesh size is given by $\hat{h}=\max_{\widehat Q\in\widehat{\mathcal Q}_{\bm\Xi}}h_{\widehat Q}$. Then, we give the following properties for later use~\cite{hughes2005isogeometric,schumaker2007spline}. 

\begin{enumerate}
\item[(P1)] \emph{Supports are unions of knot cells.}
The support of each $B_{\boldsymbol\alpha,p}$ is a product of intervals $[\xi_i,\xi_{i+p+1}]$ and therefore a union of knot cells. Any union of B-spline supports thus consists of complete knot cells and can serve as a valid patch. This property underlies the trimming construction in Section~\ref{subsec:patches} and the marking strategy in Section~\ref{subsec:local-patch-replacement}.
\item[(P2)] \emph{Local basis.}
Exactly $(p+1)^3$ basis functions are nonzero on each knot cell, and their restrictions are linearly independent polynomials of degree $p$.
\item[(P3)] \emph{Partition of unity.}
For any $\boldsymbol\xi\in\widehat\Omega$, the basis functions satisfy $\sum_{\boldsymbol\alpha\in\mathcal I} B_{\boldsymbol\alpha,p}(\boldsymbol\xi)=1$.
\end{enumerate}

Finally, we consider refinement by knot insertion. Let $\bm\Xi^+=(\Xi_1^+,\Xi_2^+,\Xi_3^+)$ be obtained from $\bm\Xi$ by inserting simple interior knots in each direction. Then the spline spaces satisfy 
\begin{equation}
S_p(\bm\Xi)\subseteq S_p(\bm\Xi^+).
\label{eq:spline-nested}
\end{equation}
Consequently, any function in $S_p(\bm\Xi)$ can be represented exactly in the refined basis, and the new coefficients are obtained by the knot insertion formula~\cite{hughes2005isogeometric}. This property plays a key role in establishing the nestedness of the discrete spaces in Section~\ref{sec:adaptive-refinement}, enabling exact transfer of discrete eigenfunctions to the refined space as initial guesses to accelerate convergence of the eigensolver at each adaptive level.

\subsection{Knot line trimming}
\label{subsec:patches}

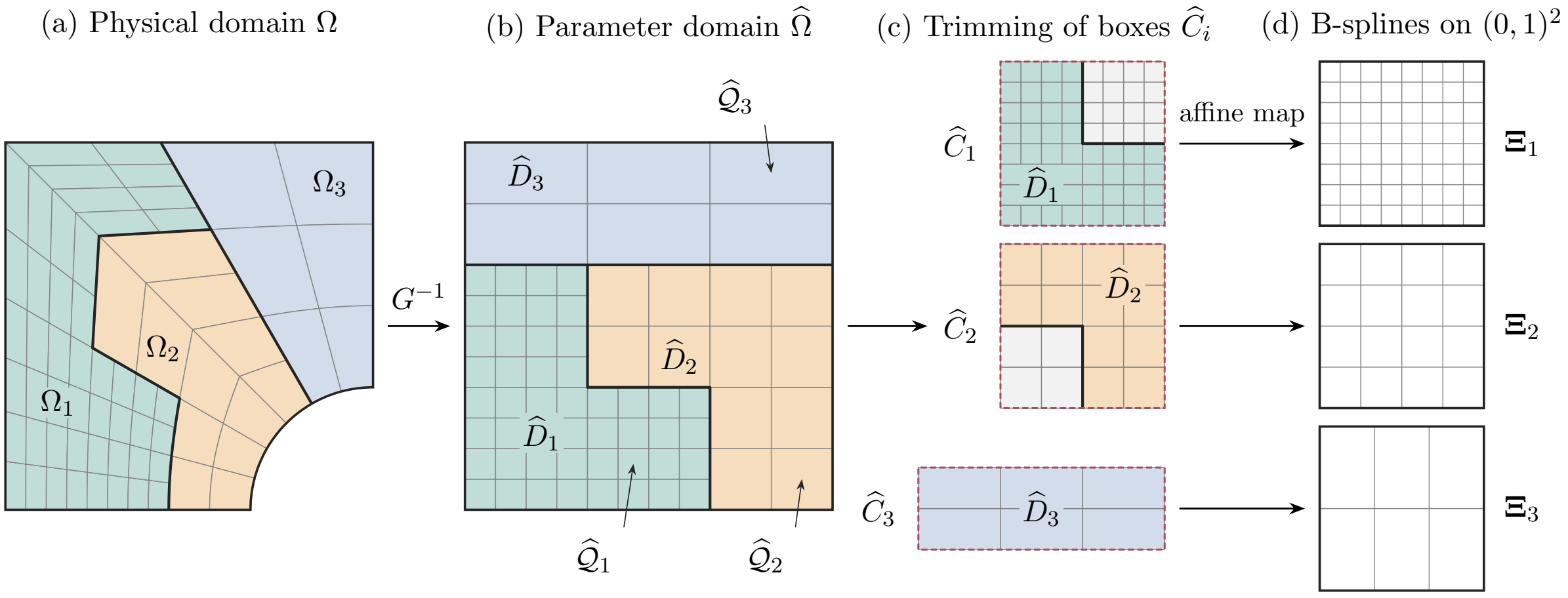
\begin{figure}[htbp]
  \centering
\begingroup
\definecolor{activechild}{RGB}{49,142,126}
\definecolor{supportone}{RGB}{224,142,39}
\definecolor{supporttwo}{RGB}{76,114,176}
\definecolor{bboxcolor}{RGB}{165,73,88}
\colorlet{fill1}{activechild!30!white}
\colorlet{fill2}{supportone!30!white}
\colorlet{fill3}{supporttwo!25!white}
\colorlet{domainline}{black!86}

\pgfmathdeclarefunction{patchrad}{2}{%
  \pgfmathparse{2+(1-#1/6)*(6/max(cos(15*#2),sin(15*#2))-2)}}
\pgfmathdeclarefunction{patchx}{2}{%
  \pgfmathparse{6-patchrad(#1,#2)*cos(15*#2)}}
\pgfmathdeclarefunction{patchy}{2}{%
  \pgfmathparse{patchrad(#1,#2)*sin(15*#2)}}
\newcommand{\mappedpoint}[2]{({patchx(#1,#2)},{patchy(#1,#2)})}
\newcommand{\continuemappedcurve}[3]{%
  -- plot[variable=\t,domain=#2:#3,samples=13]
    ({patchx(#1,\t)},{patchy(#1,\t)})}

\tikzset{
  outer/.style={draw=domainline,line width=.86pt},
  cell/.style={draw=black!48,line width=.34pt,line join=round},
  interface/.style={draw=domainline,line width=1pt,line join=round},
  rowarrow/.style={-{Stealth[length=2mm]},line width=.66pt},
  boxedge/.style={draw=bboxcolor,line width=.7pt,
                  dash pattern=on 2.2pt off 1.2pt},
  leader/.style={-{Stealth[length=1.4mm]},draw=domainline,line width=.4pt}
}

\newcommand{\patchcells}[2]{%
  \ifcase#1\relax
  \or
    \foreach \u/\v in {0/0,1/0,2/0,3/0,0/1,1/1,2/1,3/1,0/2,1/2,0/3,1/3}
      {\foreach \du/\dv in {0/0,.5/0,0/.5,.5/.5}{
         #2{1}{\u+\du}{\v+\dv}{\u+\du+.5}{\v+\dv+.5}}}
  \or
    \foreach \u/\v in {4/0,5/0,4/1,5/1,2/2,3/2,4/2,5/2,2/3,3/3,4/3,5/3}
      {#2{2}{\u}{\v}{\u+1}{\v+1}}
  \or
    \foreach \u/\v in {0/4,2/4,4/4,0/5,2/5,4/5}
      {#2{3}{\u}{\v}{\u+2}{\v+1}}
  \fi}
\newcommand{\parametercell}[5]{%
  \path[cell,fill=fill#1] ({#2},{#3}) rectangle ({#4},{#5});}
\newcommand{\physicalcellpath}[4]{%
  \mappedpoint{(#1)}{(#2)} -- \mappedpoint{(#3)}{(#2)}
    \continuemappedcurve{(#3)}{#2}{#4} -- \mappedpoint{(#1)}{(#4)}
    \continuemappedcurve{(#1)}{#4}{#2} -- cycle}
\newcommand{\physicalcell}[5]{%
  \path[cell,fill=fill#1] \physicalcellpath{#2}{#3}{#4}{#5};}
\newcommand{\inactivecell}[3]{%
  \path[cell,fill=black!5] (#1,#2) rectangle ({#1+#3},{#2+#3});}
\newcommand{\parameterinterface}{(4,0)--(4,2)--(2,2)--(2,4)}
\newcommand{\shadeall}[1]{%
  \foreach \i in {1,2,3}{\patchcells{\i}{#1}}}
\resizebox{\linewidth}{!}{%
\begin{tikzpicture}[x=.78cm,y=.78cm,font=\fontsize{10.95}{13.6}\selectfont]
  \def\firstrow{5.98}
  \def\secondrow{3}
  \def\thirdrow{.02}
  \def\boxscale{.67}
  \def\unitside{2.68}
  \def\headingheight{7.92}
  \node at (3,\headingheight) {(a) Physical domain $\Omega$};
  \begin{scope}
  \shadeall{\physicalcell}
  \draw[interface] \mappedpoint{4}{0} \continuemappedcurve{4}{0}{2}
    -- \mappedpoint{2}{2} \continuemappedcurve{2}{2}{3}
    \continuemappedcurve{2}{3}{4};
  \draw[interface] \mappedpoint{0}{4}--\mappedpoint{6}{4};
  \draw[outer] (0,0)--(0,6)--(6,6)--(6,2)
    arc[start angle=90,end angle=180,radius=2]--cycle;
  \node[fill=fill1,inner sep=1pt] at \mappedpoint{1.25}{1.25} {$\Omega_1$};
  \node at \mappedpoint{3.5}{2.5} {$\Omega_2$};
  \node at \mappedpoint{1}{5.5} {$\Omega_3$};
  \end{scope}
  \draw[rowarrow] (6.24,3)--(7.26,3)
    node[midway,above=2pt] {$G^{-1}$};

  \node at (10.50,\headingheight) {(b) Parameter domain $\widehat\Omega$};
  \begin{scope}[shift={(7.50,0)}]
    \shadeall{\parametercell}
    \draw[interface] \parameterinterface;
    \draw[interface] (0,4)--(6,4);
    \draw[outer] (0,0) rectangle (6,6);
    \node[fill=fill1,inner sep=1pt] at (1.25,1.25) {$\widehat D_1$};
    \node at (3.5,2.5) {$\widehat D_2$};
    \node at (1,5.5) {$\widehat D_3$};
    \node (cells-1) at (2.1,-.75) {$\widehat{\mathcal Q}_1$};
    \draw[leader] (cells-1.north east)--(2.75,.75);
    \node (cells-2) at (4.9,-.75) {$\widehat{\mathcal Q}_2$};
    \draw[leader] (cells-2.north east)--(5.5,.5);
    \node (cells-3) at (4.4,6.75) {$\widehat{\mathcal Q}_3$};
    \draw[leader] (cells-3.south east)--(5,5.5);
  \end{scope}

  \draw[rowarrow] (13.75,3)--(15.05,3);
  \node at (16.95,\headingheight) {(c) Trimming of boxes $\widehat C_i$};
  \begin{scope}[shift={(16.24,\firstrow)},scale=\boxscale,shift={(0,-2)}]
    \patchcells{1}{\parametercell}
    \foreach \u in {2,2.5,3,3.5}{\foreach \v in {2,2.5,3,3.5}{\inactivecell{\u}{\v}{.5}}}
    \draw[interface] (4,2)--(2,2)--(2,4);
    \draw[boxedge] (0,0) rectangle (4,4);
    \node[left=4pt] at (0,2) {$\widehat C_1$};
    \node[fill=fill1,inner sep=1pt] at (1,1) {$\widehat D_1$};
  \end{scope}
  \begin{scope}[shift={(16.24,\secondrow)},scale=\boxscale]
    \begin{scope}[shift={(-2,-2)}]
      \patchcells{2}{\parametercell}
      \foreach \u in {2,3}{\foreach \v in {0,1}{\inactivecell{\u}{\v}{1}}}
      \draw[interface] (4,0)--(4,2)--(2,2);
      \draw[boxedge] (2,0) rectangle (6,4);
      \node[left=4pt] at (2,2) {$\widehat C_2$};
      \node[fill=fill2,inner sep=1pt] at (5,3) {$\widehat D_2$};
    \end{scope}
  \end{scope}
  \begin{scope}[shift={(14.90,\thirdrow)},scale=\boxscale]
    \begin{scope}[shift={(0,-5)}]
      \patchcells{3}{\parametercell}
      \draw[boxedge] (0,4) rectangle (6,6);
      \node[left=4pt] at (0,5) {$\widehat C_3$};
      \node[fill=fill3,inner sep=1pt] at (3,5) {$\widehat D_3$};
    \end{scope}
  \end{scope}

  \node at (22.95,\headingheight) {(d) B-splines on $(0,1)^2$};
  \foreach \i/\rowy/\nx/\ny in {1/\firstrow/8/8,2/\secondrow/4/4,3/\thirdrow/3/2}{
    \draw[rowarrow] (19.16,\rowy)--(21.21,\rowy);
    \begin{scope}[shift={(21.45,\rowy)},scale=\unitside,shift={(0,-.5)}]
      \foreach \k in {1,...,\nx}{
        \draw[cell] ({\k/\nx},0)--({\k/\nx},1);}
      \foreach \k in {1,...,\ny}{
        \draw[cell] (0,{\k/\ny})--(1,{\k/\ny});}
      \draw[outer] (0,0) rectangle (1,1);
    \end{scope}
    \node[anchor=west,inner sep=0pt] at (24.45,\rowy) {$\bm\Xi_{\i}$};
  }
  \node[above=2pt,font=\fontsize{10}{12}\selectfont] at (20.185,\firstrow) {affine map};
\end{tikzpicture}%
}
\endgroup
  \caption{Schematic illustration of the patch construction.}
  \label{fig:patch-definition}
\end{figure}

To allow the spatial resolution to vary across $\Omega$, we partition
the physical domain into $N$ patches $\{\Omega_i\}_{i=1}^N$ with disjoint
interiors and $\overline{\Omega}=\bigcup_{i=1}^N\overline{\Omega_i}$.
Let $G:\widehat\Omega\to\Omega$ be a bi-Lipschitz geometry map.
For each physical patch $\Omega_i$, its preimage
$\widehat D_i=G^{-1}(\Omega_i)$ is a subregion of $\widehat\Omega$.
We enclose $\widehat D_i$ in a rectangular parameter box
$\widehat C_i\subseteq\widehat\Omega$ and specify knot vectors $\bm\Xi_i$
on this box. We then affinely rescale the box and its knot vectors to
$(0,1)^3$, construct the tensor-product B-spline basis as in
Section~\ref{sec:bsplines}, and pull the basis back to $\widehat C_i$.
Figure~\ref{fig:patch-definition} illustrates these steps.

We require $\widehat D_i$ to be made up of whole knot cells of the grid
on $\widehat C_i$. Let
$\widehat{\mathcal Q}_i\subseteq\widehat{\mathcal Q}_{\bm\Xi_i}$
be the set of retained cells. Then
\begin{equation}
\widehat D_i
=
\operatorname{int}\left(
\bigcup_{\widehat Q\in\widehat{\mathcal Q}_i}
\overline{\widehat Q}
\right).
\label{eq:patch-definition}
\end{equation}
We also assume that $G|_{\widehat D_i}$ is a $C^2$ diffeomorphism onto
$\Omega_i$, so that the mapped splines have a well-defined Laplacian
in the interior of each mapped knot cell. Since the retained cells
are whole, the boundary of $\Omega_i$ inside $\Omega$ follows mapped
knot-cell faces. We refer to this construction as
\emph{knot line trimming}.

\begin{remark}[\bf Generalization to complex geometries]
\label{rem:complex-geometry}
For the Kohn-Sham problems considered here, $\Omega$ is a cube and we use an affine geometry map $G$. 
The curved domain in
Figure~\ref{fig:patch-definition} illustrates the construction for a
more general geometry map. Since trimming is performed on knot cells
in the parameter domain, it provides a geometric foundation for
extending the method to complex geometries represented by NURBS
patches~\cite{hughes2005isogeometric,cottrell2007refinement}.
We leave a detailed analysis of this extension to future work,
including how the regularity of $G$ affects approximation on the
mapped patches~\cite{langer2015analysis}.
\end{remark}

\begin{remark}[\bf Advantages of knot line trimming]
\label{rem:trimming-advantages}
In general trimming, the boundary can intersect elements at arbitrary positions, producing cut elements~\cite{marussig2018review}. Numerical integration over the resulting irregular domains requires specialized quadrature, and the severely trimmed basis functions can degrade the system conditioning~\cite{burman2023extension}. Restoring stability typically requires ghost penalty terms or discrete extension operators~\cite{buffa2020minimal,burman2023extension}. By contrast, knot line trimming retains only complete knot cells. No cut elements arise, so standard tensor product quadrature applies on every cell without modification and no stabilization is needed. This construction also provides a natural geometric foundation for the adaptive refinement described in Section~\ref{subsec:local-patch-replacement}.
\end{remark}

On each physical patch $\Omega_i$, we define the local approximation
space by
\[
V_i
=
\left\{
\left.(\widehat v\circ G^{-1})\right|_{\Omega_i}
:\widehat v\in S_p(\bm\Xi_i)
\right\}.
\]
A spanning family for $V_i$ is obtained by restricting the B-splines on
$\widehat C_i$ to $\widehat D_i$ and mapping the nonzero restrictions
to $\Omega_i$. We extend each resulting function by zero outside its
patch and collect the extensions over all patches into the family
$\{b_\beta\}_{\beta\in\mathcal J}$.
The following proposition shows that
this family is linearly independent in $L^2(\Omega)$ and forms a
partition of unity on the union of the patch interiors.

\begin{proposition}[\bf Linear independence and partition of unity]
\label{prop:basis}
The family $\{b_\beta\}_{\beta\in\mathcal J}$ is linearly independent in $L^2(\Omega)$ and satisfies
$\sum_{\beta\in\mathcal J}b_\beta(\mathbf{r})=1$ for any $\mathbf{r}\in\bigcup_{i=1}^{N}\Omega_i$.
\end{proposition}

\begin{proof}
Assume that $\sum_{\beta\in\mathcal J}c_\beta b_\beta(\vr)=0$ in $L^2(\Omega)$. On any cell $Q=G(\widehat Q)$ with $\widehat Q\in\widehat{\mathcal Q}_i$, this sum reduces to a combination of the $(p+1)^3$ basis functions of patch $i$ that are nonzero on $Q$, whose coefficients vanish by (P2). Since any $b_\beta$ is nonzero on some cell of its patch, $c_\beta=0$ for any $\beta\in\mathcal J$. For any $\mathbf r\in\Omega_i$, patch $i$ retains all B-splines in $S_p(\bm\Xi_i)$ that are nonzero at $G^{-1}(\mathbf r)$, so $\sum_{\beta\in\mathcal J}b_\beta(\mathbf r)=1$ by (P3).
\end{proof}

To impose the homogeneous Dirichlet condition, we retain only the basis functions that vanish on $\partial\Omega$ and denote their index set by $\mathcal J_0\subseteq\mathcal J$. The global approximation space is then given by
\[
V_h
=
\bigl\{v\in L^2(\Omega):\,
v|_{\Omega_i}\in V_i,\ v|_{\partial\Omega}=0\bigr\}
=
\operatorname{span}\{b_\beta:\beta\in\mathcal J_0\}.
\]

\subsection{DG coupling}
\label{subsec:sipg}
Functions in $V_h$ may be discontinuous across the patch interfaces $F_{ij}=\partial\Omega_i\cap\partial\Omega_j$. Several weak coupling strategies can handle such nonmatching interfaces, including Nitsche's method and interior penalty formulations~\cite{ruess2014weak,gu2018adaptive,marussig2018review,langer2015analysis}. Here we collect the interfaces in the set $\mathcal F_I$ and enforce weak continuity through the symmetric interior penalty Galerkin (SIPG) method~\cite{arnold2002unified}.
For a scalar function $v$ and a vector field $\mathbf w$, we define their jumps and averages on $F_{ij}$ by
\[
\begin{aligned}
\relax[v]
&=v_i\mathbf n_i+v_j\mathbf n_j,
&
\{v\}
&=\frac12(v_i+v_j),
\\
[\mathbf w]
&=\mathbf w_i\cdot\mathbf n_i
 +\mathbf w_j\cdot\mathbf n_j,
&
\{\mathbf w\}
&=\frac12(\mathbf w_i+\mathbf w_j),
\end{aligned}
\]
where $v_i,\mathbf w_i$ and $v_j,\mathbf w_j$ are the traces
from $\Omega_i$ and $\Omega_j$, respectively,
and $\mathbf n_i,\mathbf n_j$ are the outward unit normals.
Then the SIPG bilinear form $a^{\mathrm{DG}}(\cdot,\cdot)$:  $ V_h \times V_h\rightarrow \mathbb{R}$ is given by
\begin{equation}
\begin{aligned}
a^{\mathrm{DG}}(u,v)
={}&
\sum_{i=1}^{N}\int_{\Omega_i}
\Bigl(\frac12\nabla u\cdot\nabla v+Vuv\Bigr)\,\mathrm d\mathbf r
\\
&-\frac12\sum_{F_{ij}\in\mathcal F_I}\int_{F_{ij}}
\bigl(\{\nabla u\}\cdot[v]+\{\nabla v\}\cdot[u]\bigr)\,\mathrm ds
+\sum_{F_{ij}\in\mathcal F_I}\sigma_F\int_{F_{ij}}[u]\cdot[v]\,\mathrm ds,
\end{aligned}
\label{eq:sipg-form}
\end{equation}
where $\sigma_F = C_\sigma(h_i^{-1}+h_j^{-1})$ is the penalty parameter, with $h_i$ and $h_j$ the mesh sizes of patches $\Omega_i$ and $\Omega_j$ adjacent to $F_{ij}$. The constant $C_\sigma > 0$ is independent of the partition. The same weight $\sigma_F$ can define the DG norm
\[
\|v\|_{\mathrm{DG}}^2
=
\sum_{i=1}^{N}\|v\|_{H^1(\Omega_i)}^2
+\sum_{F\in\mathcal F_I}\sigma_F\|[v]\|_{L^2(F)}^2.
\]
Removing the penalty term gives the broken $H^1$ norm $\|v\|_{\widetilde{H}^{1}(\Omega)}
=\left(\sum_{i=1}^{N}\|v\|_{H^{1}(\Omega_i)}^2\right)^{1/2}$. The discrete eigenvalue problem is then to find
$(\lambda^{\mathrm{DG}},u^{\mathrm{DG}})\in\mathbb R\times V_h$ with
$\|u^{\mathrm{DG}}\|_{L^2(\Omega)}=1$ such that
\begin{equation}
a^{\mathrm{DG}}(u^{\mathrm{DG}},v)
=
\lambda^{\mathrm{DG}}(u^{\mathrm{DG}},v)
\qquad\forall\,v\in V_h.
\label{eq:discrete-eigenproblem}
\end{equation}
For a sufficiently large $C_\sigma$, the bilinear form $a^{\mathrm{DG}}$ is bounded in the DG norm on $V_h$ and satisfies~\cite[Lemmas~3.2--3.4]{li2025dgiga}
\[
a^{\mathrm{DG}}(v,v)+c_1\|v\|_{L^2(\Omega)}^2\ge c_2\|v\|_{\mathrm{DG}}^2
\qquad\forall\,v\in V_h
\]
with constants $c_1, c_2>0$. Hence problem~\eqref{eq:discrete-eigenproblem} is a well-posed symmetric eigenvalue problem on $V_h$. 
We describe the assembly of the
Hamiltonian matrix $H$ and the mass matrix $M$ in Appendix~\ref{subsec:matrix-assembly}.

\section{Adaptive refinement}
\label{sec:adaptive-refinement} 

The DG formulation in Section~\ref{sec:dg-iga-discretization}
is defined on a given patch partition. To resolve nuclear cusps efficiently, we can exploit residual information from the computed eigenpairs to adapt this partition. 
We distribute the cell and face residual contributions among the B-spline supports and use the resulting indicators to mark supports for refinement. The marked supports define the regions that we trim from their parent patches and replace with patches with finer grids.

\subsection{Function-based residual indicators}
\label{subsec:residual-indicators}

To guide local patch replacement, we associate residual indicators
for the DG eigenvalue problem~\eqref{eq:discrete-eigenproblem} with
individual B-spline supports, using the partition-of-unity weighting
of~\cite{buffa2018posteriori}. Throughout this section, the
superscript~$\ell$ denotes the adaptive level, with $\ell=1$ for the
initial mesh. We denote the cells by $\mathcal Q^\ell$, the interior
mesh faces by $\mathcal F_h^\ell$, and the faces on patch interfaces by
$\mathcal F_I^\ell\subseteq\mathcal F_h^\ell$. The full B-spline family
at level~$\ell$ is denoted by
$\{b_\beta^\ell\}_{\beta\in\mathcal J^\ell}$.

For each eigenpair
$(\lambda_j^{\mathrm{DG},\ell},u_j^{\mathrm{DG},\ell})$
of~\eqref{eq:discrete-eigenproblem} and each $Q\in\mathcal Q^\ell$,
the cell residual is
\[
\mathcal R_j^\ell\big|_Q
=
\lambda_j^{\mathrm{DG},\ell}\,
u_j^{\mathrm{DG},\ell}\big|_Q
+
\frac12\Delta\bigl(u_j^{\mathrm{DG},\ell}\big|_Q\bigr)
-
V\,u_j^{\mathrm{DG},\ell}\big|_Q.
\]
The face contributions account for the normal flux jump across
interior mesh faces and the penalized solution jump across patch
interfaces. For each $F\in\mathcal F_h^\ell$ shared by the cells $Q^+$
and $Q^-$, we set $h_F^\ell=\min\{h_{Q^+}^\ell,h_{Q^-}^\ell\}$.

To assign these residual contributions to individual B-spline supports, we weight the cell integrals by $b_\beta^\ell$ and the face
integrals by its average trace $\{b_\beta^\ell\}$. The resulting
\emph{function-based residual indicator} for the $j$th eigenpair and
$\beta\in\mathcal J^\ell$ is
\begin{equation}
\label{eq:support-indicator}
\begin{aligned}
\eta_j^\ell(\beta)^2
={}&
\sum_{Q\in\mathcal Q^\ell}
\int_Q
|h_Q^\ell\mathcal R_j^\ell|^2\,
b_\beta^\ell\,\mathrm d\mathbf r
+
\sum_{F\in\mathcal F_h^\ell}
h_F^\ell
\int_F
\left|
\left[\frac12\nabla u_j^{\mathrm{DG},\ell}\right]
\right|^2
\{b_\beta^\ell\}\,\mathrm ds
\\
&+
\sum_{F\in\mathcal F_I^\ell}
\sigma_F^\ell
\int_F
\left|[u_j^{\mathrm{DG},\ell}]\right|^2
\{b_\beta^\ell\}\,\mathrm ds.
\end{aligned}
\end{equation}
For each support, we sum the squared indicators over the occupied
states to obtain the \emph{combined indicator}. Summing over all
supports then gives the \emph{total residual estimator}
\begin{equation}
\label{eq:global-estimator}
\eta^\ell(\beta)^2
=
\sum_{j=1}^{N_{\rm occ}}\eta_j^\ell(\beta)^2,
\qquad
(\eta^\ell_{\rm tot})^2
=
\sum_{\beta\in\mathcal J^\ell}\eta^\ell(\beta)^2.
\end{equation}
The partition of unity gives
$\sum_{\beta\in\mathcal J^\ell}b_\beta^\ell=1$ on each cell.
Taking average traces gives
$\sum_{\beta\in\mathcal J^\ell}\{b_\beta^\ell\}=1$ on each interior face.
Thus, summing~\eqref{eq:support-indicator} over the supports recovers
the unweighted cell and face contributions
\begin{equation*}
(\eta^\ell_{\rm tot})^2
=
\sum_{j=1}^{N_{\rm occ}}\Bigg[
\sum_{Q\in\mathcal Q^\ell}
\|h_Q^\ell\mathcal R_j^\ell\|_{L^2(Q)}^2
+
\sum_{F\in\mathcal F_h^\ell}
h_F^\ell
\left\|
\left[\frac12\nabla u_j^{\mathrm{DG},\ell}\right]
\right\|_{L^2(F)}^2
+
\sum_{F\in\mathcal F_I^\ell}
\sigma_F^\ell
\left\|[u_j^{\mathrm{DG},\ell}]\right\|_{L^2(F)}^2
\Bigg].
\end{equation*}

For a repeated eigenvalue of multiplicity $m$, any orthonormal set of $m$ eigenfunctions in its eigenspace gives the same contribution to the combined indicator $\eta^\ell(\beta)$.
In fact, two such bases are related by an orthogonal transformation. The cell residuals
and face jumps are linear in the eigenfunctions at a fixed eigenvalue,
so they undergo the same transformation, which preserves the sum of
their squares.

\subsection{Local patch replacement}
\label{subsec:local-patch-replacement}
The combined indicator assigns a contribution to each B-spline support. By~(P1), every union of B-spline supports consists of complete knot cells and can serve as a patch, so the supports selected by D\"orfler marking define valid patch replacements directly, without any auxiliary mesh operations. Given the multi-patch partition and the computed eigenpairs at level~$\ell$, we construct the partition at level~$\ell+1$ as follows.

\medskip
\noindent\textbf{Marking.}\quad
Given a marking parameter $0<\theta<1$, we select
a set of support indices
$\mathcal M^\ell\subseteq\mathcal J^\ell$
by D\"orfler marking~\cite{dorfler1996convergent} such that
\begin{equation}
\label{eq:dorfler}
\sum_{\beta\in\mathcal M^\ell}
\eta^\ell(\beta)^2
\ge
\theta\,(\eta^\ell_{\rm tot})^2.
\end{equation}
The set $\mathcal M^\ell$ is constructed by sorting the squared indicators in nonincreasing order and accumulating support indices until the criterion~\eqref{eq:dorfler} is met.

\begin{figure}[htbp]
\centering
\begingroup
\definecolor{rrmarked}{RGB}{224,142,39}
\definecolor{rrsupport}{RGB}{76,114,176}
\resizebox{\linewidth}{!}{%
\begin{tikzpicture}[
  x=3.9mm,y=3.9mm,font=\small,
  coarse/.style={draw=black!32,line width=.24pt},
  frame/.style={draw=black!85,line width=.62pt},
  region label/.style={inner sep=.6pt,font=\small},
  leader/.style={->,>=stealth,line width=.45pt}
]
\def\rrCoarseGrid{%
  \foreach \k in {1,...,8} \draw[coarse] (\k,0)--(\k,7);
  \foreach \k in {1,...,6} \draw[coarse] (0,\k)--(9,\k);
}
\def\rrFrame{\draw[frame] (0,0) rectangle (9,7);}
\def\rrConnected{(1,1)--(4,1)--(4,2)--(6,2)--(6,5)--(3,5)--(3,4)--(1,4)--cycle}
\def\rrLeftRegion{(1,1)--(4,1)--(4,4)--(3,4)--(3,6)--(0,6)--(0,3)--(1,3)--cycle}
\def\rrRightRegion{(5,2) rectangle (8,5)}
\def\rrWhole{(0,0) rectangle (9,7)}

\node[anchor=east,align=right] at (-.45,3.5) {Replacement\\region $D_i^\ell$};
\foreach \offset/\heading in {0/{(a) No replacement},10.3/{(b) Single component},
    20.6/{(c) Multiple components},30.9/{(d) Full replacement}}{
  \node[font=\footnotesize] at (\offset+4.5,7.85) {\heading};
}

\begin{scope}
  \rrCoarseGrid \rrFrame
  \node[region label] at (4.5,4.18) {$D_i^\ell=\varnothing$};
  \node[region label] at (4.5,2.82) {$\Omega_i^{\mathrm r,\ell}=\Omega_i^\ell$};
\end{scope}
\begin{scope}[shift={(10.3,0)}]
  \fill[rrmarked!26] \rrConnected;
  \rrCoarseGrid
  \draw[rrmarked!76!black,line width=.70pt] (3,4)--(1,4)--(1,1)--(4,1)--(4,2);
  \draw[rrmarked!76!black,line width=.70pt,dashed] (4,2)--(4,4)--(3,4);
  \draw[rrsupport,line width=.70pt] (3,4)--(3,5)--(6,5)--(6,2)--(4,2);
  \draw[rrsupport,line width=.70pt,dashed] (4,2)--(3,2)--(3,4);
  \rrFrame
  \node[region label,font=\footnotesize] (rrMark) at (4.45,6.34) {Marked supports};
  \draw[leader,rrmarked!74!black] ([xshift=-4.4mm]rrMark.south) -- (2.48,4.02);
  \draw[leader,rrsupport] ([xshift=3.1mm]rrMark.south) -- (5.25,5.02);
  \node[region label] at (3.08,3) {$D_{i,1}^\ell$};
  \node[region label] at (7.45,4.50) {$\Omega_i^{\mathrm r,\ell}$};
\end{scope}
\begin{scope}[shift={(20.6,0)}]
  \fill[rrmarked!26] \rrLeftRegion;
  \fill[rrmarked!26] \rrRightRegion;
  \rrCoarseGrid
  \draw[rrmarked!76!black,line width=.70pt] (1,3)--(1,1)--(4,1)--(4,4)--(3,4);
  \draw[rrmarked!76!black,line width=.70pt,dashed] (3,4)--(1,4)--(1,3);
  \draw[rrsupport,line width=.70pt] (3,4)--(3,6)--(0,6)--(0,3)--(1,3);
  \draw[rrsupport,line width=.70pt,dashed] (1,3)--(3,3)--(3,4);
  \draw[rrmarked!76!black,line width=.70pt] \rrRightRegion;
  \rrFrame
  \node[region label] at (2.00,3.5) {$D_{i,1}^\ell$};
  \node[region label] at (6.52,3.55) {$D_{i,2}^\ell$};
  \node[region label] at (6.35,6.04) {$\Omega_i^{\mathrm r,\ell}$};
\end{scope}
\begin{scope}[shift={(30.9,0)}]
  \fill[rrmarked!26] \rrWhole;
  \rrCoarseGrid \rrFrame
  \node[region label] at (4.5,3.5) {$D_i^\ell=\Omega_i^\ell$};
\end{scope}
\end{tikzpicture}%
}
\endgroup
\caption{Four cases of replacement regions and the resulting patch partitions.}
\label{fig:replacement-region-cases}
\end{figure}
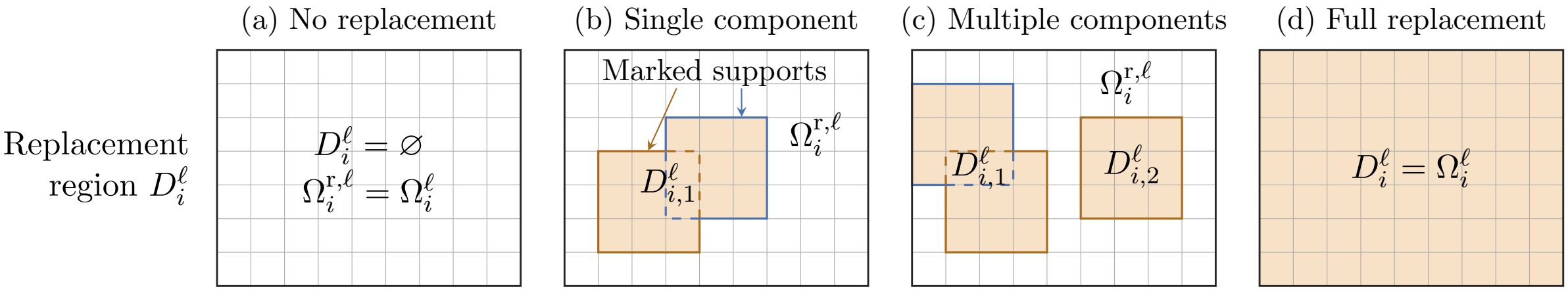

\medskip
\noindent\textbf{Replacement region.}\quad
The selected supports determine the replacement region within each patch
$\Omega_i^\ell$
\[
D_i^\ell
=
\operatorname{int}\left(
\Omega_i^\ell
\cap
\bigcup_{\beta\in\mathcal M^\ell}
\operatorname{supp}b_\beta^\ell
\right).
\]
This region is a union of complete knot cells and decomposes into $m_i^\ell$ connected components $D_i^\ell = \bigcup_{\nu=1}^{m_i^\ell}D_{i,\nu}^\ell$, where two knot cells are connected if they share a face. We call $\Omega_i^\ell$ the \emph{parent patch} and trim $D_i^\ell$ from it. Each connected component $D_{i,\nu}^\ell$ becomes a \emph{child patch}, and the parent discretization is retained on the complementary region
\[
\Omega_i^{\mathrm r,\ell}
=
\operatorname{int}\left(
\Omega_i^\ell\setminus\overline{D_i^\ell}
\right).
\]
Depending on the marking, $D_i^\ell$ ranges from the empty set to the entire patch~$\Omega_i^\ell$. Figure~\ref{fig:replacement-region-cases} illustrates the four cases and the resulting partitions.

\begin{figure}[htbp]
  \centering
  \subfigure[]{\includegraphics[width=0.49\linewidth]{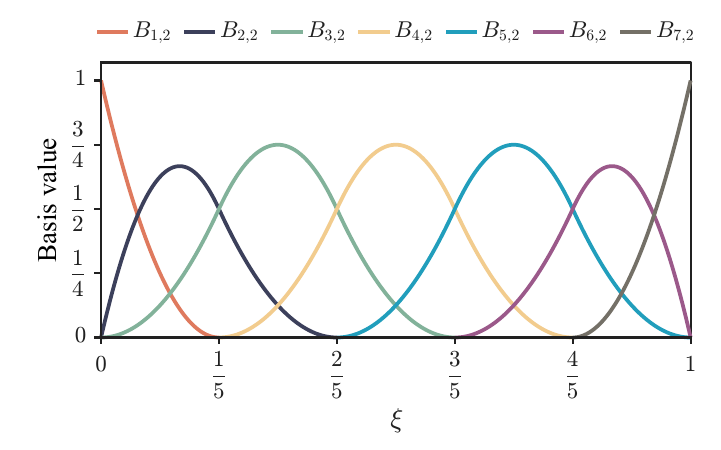}}\hfill
  \subfigure[]{\includegraphics[width=0.49\linewidth]{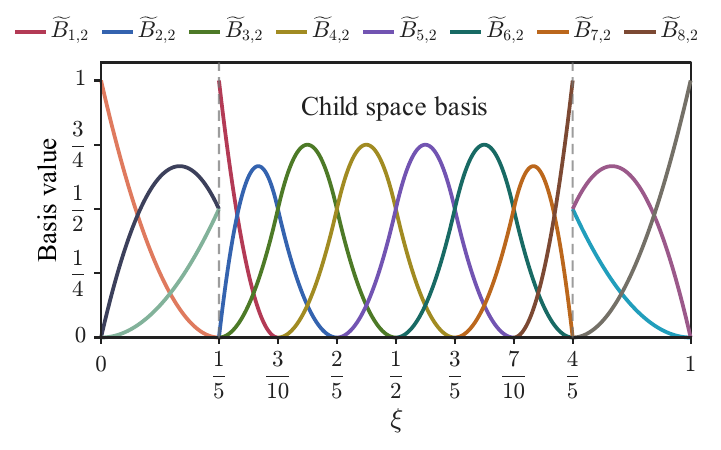}}
  \caption{Univariate B-spline basis functions before and after patch replacement.}
  \label{fig:bspline-replacement}
\end{figure}

\medskip
\noindent\textbf{Child space construction.}\quad
To equip $D_{i,\nu}^\ell$ with a tensor product spline space, we proceed as follows. Let $\widehat C_{i,\nu}$ denote the smallest rectangular parameter box containing $G^{-1}(D_{i,\nu}^\ell)$ whose faces lie on parent knot lines. The parent knot vectors are restricted to $\widehat C_{i,\nu}$, retaining all interior knots and assigning endpoint multiplicity $p+1$ in each direction. Every nonzero knot span is then bisected while the degree $p$ remains unchanged. The resulting splines are mapped by $G$ and restricted to $D_{i,\nu}^\ell$ to form the child space, following the construction of Section~\ref{subsec:patches}. Figure~\ref{fig:bspline-replacement} shows the parent and child basis functions for $p=2$ in one coordinate direction. Restricting the parent knot vector
$\Xi=\{0,0,0,\frac15,\frac25,\frac35,\frac45,1,1,1\}$~(a)
to~$[\frac15,\frac45]$ and bisecting each span yields the child basis~(b).

After discarding empty retained regions and relabeling, the updated patch family is
\[
\begin{aligned}
\{\Omega_j^{\ell+1}\}_{j=1}^{N^{\ell+1}}
={}&
\left\{
\Omega_i^{\mathrm r,\ell}:
1\le i\le N^\ell,\
\Omega_i^{\mathrm r,\ell}\ne\varnothing
\right\}
\cup
\left\{
D_{i,\nu}^\ell:
1\le i\le N^\ell,\
1\le \nu\le m_i^\ell
\right\}.
\end{aligned}
\]
The updated patches, which have disjoint interiors and cover~$\Omega$, are coupled across the newly created interfaces through the SIPG formulation of Section~\ref{subsec:sipg}. Figure~\ref{fig:patch-replacement-summary} illustrates this process in the parameter and physical domains.

\begingroup
\definecolor{supportone}{RGB}{224,142,39}
\definecolor{supporttwo}{RGB}{76,114,176}
\definecolor{activechild}{RGB}{49,142,126}
\definecolor{bboxcolor}{RGB}{165,73,88}
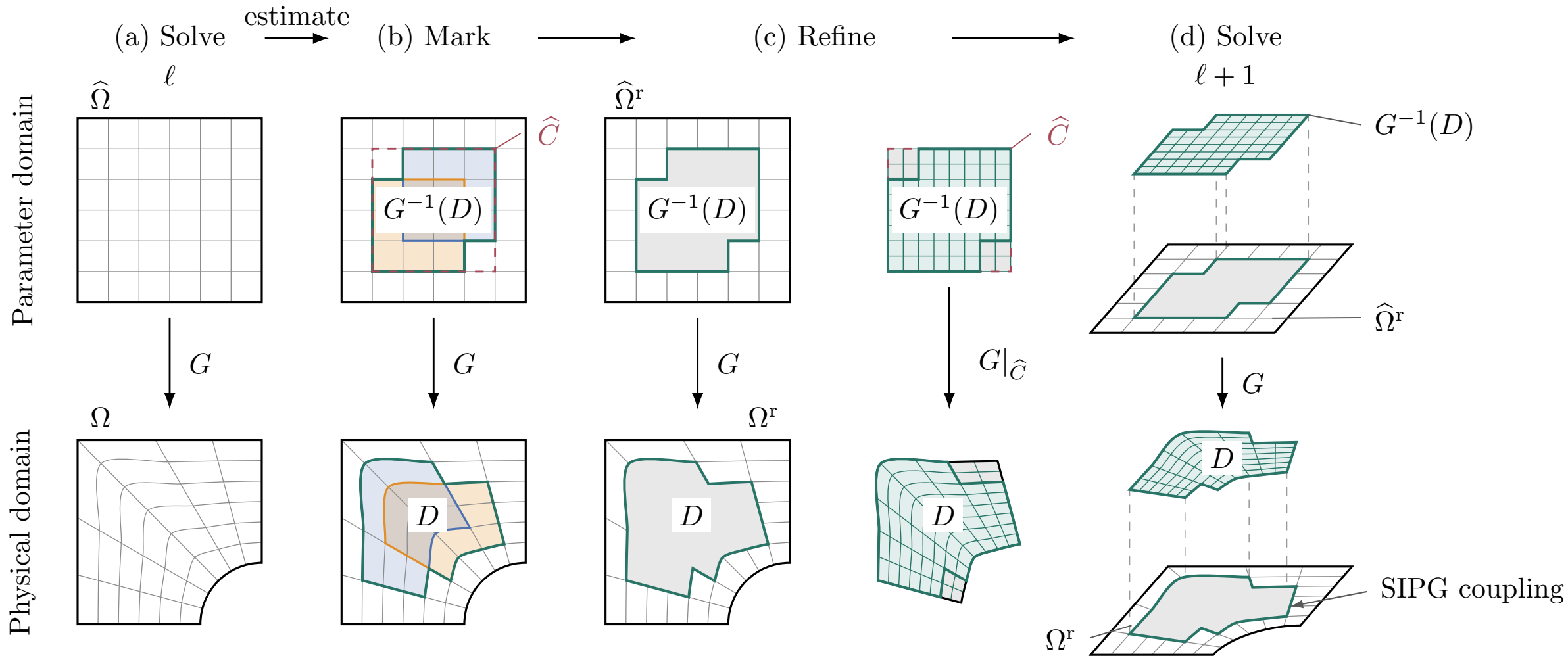
\begin{figure}[htbp]
  \centering
  \resizebox{\textwidth}{!}{%
  \begin{tikzpicture}[
    x=0.375cm,
    y=0.375cm,
    >=Latex,
    font=\fontsize{10}{12}\selectfont,
    text=black,
    frame/.style={draw=black,line width=0.72pt},
    coarse/.style={draw=black!45,line width=0.30pt},
    fine/.style={draw=activechild!82!black,line width=0.32pt},
    region/.style={draw=activechild!82!black,line width=0.92pt},
    arrow/.style={-{Latex[length=2mm,width=1.4mm]},line width=0.65pt},
    guide/.style={draw=black!40,dashed,line width=0.35pt},
    plabel/.style={align=center},
    slabel/.style={align=center,fill=white,inner sep=2.5pt},
    oblique/.style={cm={1,0,0.42,0.48,(0,0)}}
  ]
\def\DhatPath{
      (1,1)--(4,1)--(4,2)--(5,2)--(5,5)--(2,5)--(2,4)--(1,4)--cycle
    }
    
    \def\PhysicalPatchPath{
      (0,0)--(0,6)--(6,6)--(6,2)
      arc[start angle=90,end angle=180,radius=2]--cycle
    }
    \def\PhysicalTension{0.13875}
    \def\PhysicalSmoothFirst#1#2#3{
      .. controls (#1) and
      ($ (#2)-\PhysicalTension*(#3)+\PhysicalTension*(#1) $)
      .. (#2)
    }
    \def\PhysicalSmoothMiddle#1#2#3#4{
      .. controls
      ($ (#2)+\PhysicalTension*(#3)-\PhysicalTension*(#1) $) and
      ($ (#3)-\PhysicalTension*(#4)+\PhysicalTension*(#2) $)
      .. (#3)
    }
    \def\PhysicalSmoothLast#1#2#3{
      .. controls
      ($ (#2)+\PhysicalTension*(#3)-\PhysicalTension*(#1) $) and (#3)
      .. (#3)
    }
    \def\PhysicalSmoothSeven#1#2#3#4#5#6#7{
      (#1)
      \PhysicalSmoothFirst{#1}{#2}{#3}
      \PhysicalSmoothMiddle{#1}{#2}{#3}{#4}
      \PhysicalSmoothMiddle{#2}{#3}{#4}{#5}
      \PhysicalSmoothMiddle{#3}{#4}{#5}{#6}
      \PhysicalSmoothMiddle{#4}{#5}{#6}{#7}
      \PhysicalSmoothLast{#5}{#6}{#7}
    }
    \def\VOneA{6.000,2.667} \def\VOneB{5.301,2.610}
    \def\VOneC{4.589,2.443} \def\VOneD{3.821,2.179}
    \def\VOneE{3.557,1.411} \def\VOneF{3.390,0.699}
    \def\VOneG{3.333,0.000}
    \def\VTwoA{6.000,3.333} \def\VTwoB{5.119,3.288}
    \def\VTwoC{4.179,3.155} \def\VTwoD{3.057,2.943}
    \def\VTwoE{2.845,1.821} \def\VTwoF{2.712,0.881}
    \def\VTwoG{2.667,0.000}
    \def\VThreeA{6.000,4.000} \def\VThreeB{4.937,3.966}
    \def\VThreeC{3.768,3.866} \def\VThreeD{2.293,3.707}
    \def\VThreeE{2.134,2.232} \def\VThreeF{2.034,1.063}
    \def\VThreeG{2.000,0.000}
    \def\VFourA{6.000,4.667} \def\VFourB{4.756,4.644}
    \def\VFourC{3.357,4.577} \def\VFourD{1.529,4.471}
    \def\VFourE{1.423,2.643} \def\VFourF{1.356,1.244}
    \def\VFourG{1.333,0.000}
    \def\VFiveA{6.000,5.333} \def\VFiveB{4.574,5.322}
    \def\VFiveC{2.947,5.289} \def\VFiveD{0.764,5.236}
    \def\VFiveE{0.711,3.053} \def\VFiveF{0.678,1.426}
    \def\VFiveG{0.667,0.000}

    \def\PhysicalDPath{
      (\VOneB)
      \PhysicalSmoothMiddle{\VOneA}{\VOneB}{\VOneC}{\VOneD}
      \PhysicalSmoothMiddle{\VOneB}{\VOneC}{\VOneD}{\VOneE}
      \PhysicalSmoothMiddle{\VOneC}{\VOneD}{\VOneE}{\VOneF}
      --(\VTwoE)
      \PhysicalSmoothMiddle{\VTwoD}{\VTwoE}{\VTwoF}{\VTwoG}
      --(\VFiveF)
      \PhysicalSmoothMiddle{\VFiveG}{\VFiveF}{\VFiveE}{\VFiveD}
      \PhysicalSmoothMiddle{\VFiveF}{\VFiveE}{\VFiveD}{\VFiveC}
      \PhysicalSmoothMiddle{\VFiveE}{\VFiveD}{\VFiveC}{\VFiveB}
      --(\VFourC)
      \PhysicalSmoothMiddle{\VFourD}{\VFourC}{\VFourB}{\VFourA}
      --cycle
    }
    \def\PhysicalBoxPath{
      (\VOneB)
      \PhysicalSmoothMiddle{\VOneA}{\VOneB}{\VOneC}{\VOneD}
      \PhysicalSmoothMiddle{\VOneB}{\VOneC}{\VOneD}{\VOneE}
      \PhysicalSmoothMiddle{\VOneC}{\VOneD}{\VOneE}{\VOneF}
      \PhysicalSmoothMiddle{\VOneD}{\VOneE}{\VOneF}{\VOneG}
      --(\VFiveF)
      \PhysicalSmoothMiddle{\VFiveG}{\VFiveF}{\VFiveE}{\VFiveD}
      \PhysicalSmoothMiddle{\VFiveF}{\VFiveE}{\VFiveD}{\VFiveC}
      \PhysicalSmoothMiddle{\VFiveE}{\VFiveD}{\VFiveC}{\VFiveB}
      \PhysicalSmoothMiddle{\VFiveD}{\VFiveC}{\VFiveB}{\VFiveA}
      --cycle
    }
    \def\PhysicalSupportOnePath{
      (\VOneB)
      \PhysicalSmoothMiddle{\VOneA}{\VOneB}{\VOneC}{\VOneD}
      \PhysicalSmoothMiddle{\VOneB}{\VOneC}{\VOneD}{\VOneE}
      \PhysicalSmoothMiddle{\VOneC}{\VOneD}{\VOneE}{\VOneF}
      --(\VFourE)
      \PhysicalSmoothMiddle{\VFourF}{\VFourE}{\VFourD}{\VFourC}
      \PhysicalSmoothMiddle{\VFourE}{\VFourD}{\VFourC}{\VFourB}
      \PhysicalSmoothMiddle{\VFourD}{\VFourC}{\VFourB}{\VFourA}
      --cycle
    }
    \def\PhysicalSupportTwoPath{
      (\VTwoC)
      \PhysicalSmoothMiddle{\VTwoB}{\VTwoC}{\VTwoD}{\VTwoE}
      \PhysicalSmoothMiddle{\VTwoC}{\VTwoD}{\VTwoE}{\VTwoF}
      \PhysicalSmoothMiddle{\VTwoD}{\VTwoE}{\VTwoF}{\VTwoG}
      --(\VFiveF)
      \PhysicalSmoothMiddle{\VFiveG}{\VFiveF}{\VFiveE}{\VFiveD}
      \PhysicalSmoothMiddle{\VFiveF}{\VFiveE}{\VFiveD}{\VFiveC}
      \PhysicalSmoothMiddle{\VFiveE}{\VFiveD}{\VFiveC}{\VFiveB}
      --cycle
    }
    \def\DrawPhysicalGridLines#1{
      \draw[#1] (5.482,1.932)--(4.392,6.000);
      \draw[#1] (5.000,1.732)--(2.536,6.000);
      \draw[#1] (4.586,1.414)--(0.000,6.000);
      \draw[#1] (4.268,1.000)--(0.000,3.464);
      \draw[#1] (4.068,0.518)--(0.000,1.608);
      \draw[#1] \PhysicalSmoothSeven
      {\VOneA}{\VOneB}{\VOneC}{\VOneD}{\VOneE}{\VOneF}{\VOneG};
      \draw[#1] \PhysicalSmoothSeven
      {\VTwoA}{\VTwoB}{\VTwoC}{\VTwoD}{\VTwoE}{\VTwoF}{\VTwoG};
      \draw[#1] \PhysicalSmoothSeven
      {\VThreeA}{\VThreeB}{\VThreeC}{\VThreeD}
      {\VThreeE}{\VThreeF}{\VThreeG};
      \draw[#1] \PhysicalSmoothSeven
      {\VFourA}{\VFourB}{\VFourC}{\VFourD}{\VFourE}{\VFourF}{\VFourG};
      \draw[#1] \PhysicalSmoothSeven
      {\VFiveA}{\VFiveB}{\VFiveC}{\VFiveD}{\VFiveE}{\VFiveF}{\VFiveG};
    }
    \def\DrawPhysicalGrid{
      \DrawPhysicalGridLines{coarse}
      \draw[frame] \PhysicalPatchPath;
    }
    \def\DrawFinePhysicalGridLines#1{
      \draw[#1] (5.235,1.848)--(3.515,6.000);
      \draw[#1] (4.782,1.587)--(1.396,6.000);
      \draw[#1] (4.413,1.218)--(0.000,4.604);
      \draw[#1] (4.152,0.765)--(0.000,2.485);
      \draw[#1] plot[smooth] coordinates {
        (6.000,3.000) (5.210,2.949) (4.384,2.799)
        (3.439,2.561) (3.201,1.616) (3.051,0.790) (3.000,0.000)
      };
      \draw[#1] plot[smooth] coordinates {
        (6.000,3.667) (5.028,3.627) (3.973,3.510)
        (2.675,3.325) (2.490,2.027) (2.373,0.972) (2.333,0.000)
      };
      \draw[#1] plot[smooth] coordinates {
        (6.000,4.333) (4.846,4.305) (3.563,4.222)
        (1.911,4.089) (1.778,2.437) (1.695,1.154) (1.667,0.000)
      };
      \draw[#1] plot[smooth] coordinates {
        (6.000,5.000) (4.665,4.983) (3.152,4.933)
        (1.146,4.854) (1.067,2.848) (1.017,1.335) (1.000,0.000)
      };
    }

    \def\DrawParameterGridLines#1{
      \foreach \k in {1,...,5}{
        \draw[#1] (\k,0)--(\k,6);
        \draw[#1] (0,\k)--(6,\k);
      }
    }
    \def\DrawChildParameterGridLines#1{
      \foreach \k in {1,1.5,...,5}{
        \draw[#1] (\k,1)--(\k,5);
        \draw[#1] (1,\k)--(5,\k);
      }
    }

    \node[plabel] at (3,19.1) {(a) Solve};
    \node[plabel] at (11.6,19.1) {(b) Mark};
    \node[plabel] at (24.0,19.1) {(c) Refine};
    \node[plabel] at (37.4,19.1) {(d) Solve};
    \node[plabel] at (3,17.9) {$\ell$};
    \node[plabel] at (37.4,17.9) {$\ell+1$};
    \draw[arrow] (6.1,19.1)--(8.2,19.1);
    \node[slabel] at (7.15,19.85) {estimate};
    \draw[arrow] (15.0,19.1)--(18.2,19.1);
    \draw[arrow] (28.5,19.1)--(32.5,19.1);
    \node[plabel,rotate=90] at (-1.8,13.5) {Parameter domain};
    \node[plabel,rotate=90] at (-1.8,3.0) {Physical domain};

    \begin{scope}[shift={(0,10.5)}]
      \DrawParameterGridLines{coarse}
      \draw[frame] (0,0) rectangle (6,6);
      \node[slabel] at (0.75,6.75) {$\widehat\Omega$};
    \end{scope}
    \begin{scope}
      \DrawPhysicalGrid
      \node[slabel] at (0.75,6.75) {$\Omega$};
    \end{scope}

    \begin{scope}[shift={(8.6,10.5)}]
      \fill[supportone,fill opacity=0.22] (1,1) rectangle (4,4);
      \fill[supporttwo,fill opacity=0.18] (2,2) rectangle (5,5);
      \DrawParameterGridLines{coarse}
      \draw[frame] (0,0) rectangle (6,6);
      \draw[supportone,line width=0.72pt] (1,1) rectangle (4,4);
      \draw[supporttwo,line width=0.72pt] (2,2) rectangle (5,5);
      \draw[region] \DhatPath;
      \draw[bboxcolor,dashed,line width=0.65pt] (1,1) rectangle (5,5);
      \node[slabel] at (3,3) {$G^{-1}(D)$};
      \node[plabel,text=bboxcolor,anchor=west] (marked-box) at (6.0,5.6) {$\widehat C$};
      \draw[bboxcolor,line width=0.4pt,shorten <=2pt] (marked-box.west)--(5,5);
    \end{scope}
    \begin{scope}[shift={(8.6,0)}]
      \fill[supportone,fill opacity=0.22] \PhysicalSupportOnePath;
      \fill[supporttwo,fill opacity=0.18] \PhysicalSupportTwoPath;
      \DrawPhysicalGrid
      \draw[supportone,line width=0.72pt] \PhysicalSupportOnePath;
      \draw[supporttwo,line width=0.72pt] \PhysicalSupportTwoPath;
      \draw[region] \PhysicalDPath;
      \node[slabel] at (2.8,3.55) {$D$};
    \end{scope}

    \begin{scope}[shift={(17.2,10.5)}]
      \fill[black!9] \DhatPath;
      \begin{scope}[even odd rule]
        \clip (0,0) rectangle (6,6) \DhatPath;
        \DrawParameterGridLines{coarse}
      \end{scope}
      \draw[frame] (0,0) rectangle (6,6);
      \draw[region] \DhatPath;
      \node[slabel] at (3,3) {$G^{-1}(D)$};
      \node[slabel] at (0.8,6.75) {$\widehat\Omega^{\mathrm r}$};
    \end{scope}
    \begin{scope}[shift={(17.2,0)}]
      \fill[black!9] \PhysicalDPath;
      \begin{scope}[even odd rule]
        \clip \PhysicalPatchPath \PhysicalDPath;
        \DrawPhysicalGridLines{coarse}
      \end{scope}
      \draw[frame] \PhysicalPatchPath;
      \draw[region] \PhysicalDPath;
      \node[slabel] at (2.8,3.55) {$D$};
      \node[slabel] at (5.15,6.75) {$\Omega^{\mathrm r}$};
    \end{scope}

    \begin{scope}[shift={(25.4,10.5)}]
      \fill[black!9] (1,1) rectangle (5,5);
      \fill[activechild!14] \DhatPath;
      \DrawChildParameterGridLines{fine}
      \draw[bboxcolor,dashed,line width=0.65pt] (1,1) rectangle (5,5);
      \draw[region] \DhatPath;
      \node[slabel] at (3,3) {$G^{-1}(D)$};
      \node[plabel,text=bboxcolor,anchor=west] (child-box) at (5.8,5.6) {$\widehat C$};
      \draw[bboxcolor,line width=0.4pt,shorten <=2pt] (child-box.west)--(5,5);
    \end{scope}
    \begin{scope}[shift={(25.4,0)}]
      \fill[black!9] \PhysicalBoxPath;
      \fill[activechild!14] \PhysicalDPath;
      \begin{scope}
        \clip \PhysicalBoxPath;
        \DrawPhysicalGridLines{fine}
        \DrawFinePhysicalGridLines{fine}
      \end{scope}
      \draw[frame] \PhysicalBoxPath;
      \draw[region] \PhysicalDPath;
      \node[slabel] at (2.8,3.55) {$D$};
    \end{scope}

    \begin{scope}[shift={(33,9.5)},oblique]
      \foreach \name/\point in {a/{1,1},b/{4,1},c/{5,5},d/{2,5}}{
        \coordinate (parameter-lower-\name) at (\point);
      }
    \end{scope}
    \foreach \name in {a,b,c,d}{
      \coordinate (parameter-upper-\name) at ($(parameter-lower-\name)+(0,4.7)$);
      \draw[guide] (parameter-lower-\name)--(parameter-upper-\name);
    }
    \begin{scope}[shift={(33,9.5)},oblique]
      \fill[black!9] \DhatPath;
      \begin{scope}[even odd rule]
        \clip (0,0) rectangle (6,6) \DhatPath;
        \DrawParameterGridLines{coarse}
      \end{scope}
      \draw[frame] (0,0) rectangle (6,6);
      \draw[region] \DhatPath;
      \coordinate (parameter-retained) at (5.5,1);
    \end{scope}
    \begin{scope}[shift={(33,14.2)},oblique]
      \fill[activechild!14] \DhatPath;
      \begin{scope}
        \clip \DhatPath;
        \DrawChildParameterGridLines{fine}
      \end{scope}
      \draw[region] \DhatPath;
      \coordinate (parameter-fine) at (5,5);
    \end{scope}
    \node[slabel,anchor=west] (parameter-fine-label) at (42.0,16.25) {$G^{-1}(D)$};
    \draw[black!65,line width=0.45pt,shorten <=2pt] (parameter-fine-label.west)--(parameter-fine);
    \node[slabel,anchor=west] (parameter-coarse-label) at (42.0,10.0) {$\widehat\Omega^{\mathrm r}$};
    \draw[black!65,line width=0.45pt,shorten <=2pt] (parameter-coarse-label.west)--(parameter-retained);

    \begin{scope}[shift={(33,-1)},oblique]
      \foreach \name/\point in {a/{\VOneB},b/{\VTwoF},c/{\VFiveF},d/{\VFiveC}}{
        \coordinate (physical-lower-\name) at (\point);
      }
    \end{scope}
    \foreach \name in {a,b,c,d}{
      \coordinate (physical-upper-\name) at ($(physical-lower-\name)+(0,4.7)$);
      \draw[guide] (physical-lower-\name)--(physical-upper-\name);
    }
    \begin{scope}[shift={(33,-1)},oblique]
      \fill[black!9] \PhysicalDPath;
      \begin{scope}[even odd rule]
        \clip \PhysicalPatchPath \PhysicalDPath;
        \DrawPhysicalGridLines{coarse}
      \end{scope}
      \draw[frame] \PhysicalPatchPath;
      \draw[region] \PhysicalDPath;
      \coordinate (physical-interface) at (\VTwoB);
      \coordinate (physical-retained) at (0.5,2.0);
    \end{scope}
    \node[slabel,anchor=east] (physical-coarse-label) at (32.8,-0.5) {$\Omega^{\mathrm r}$};
    \draw[black!65,line width=0.45pt,shorten <=2pt] (physical-coarse-label.east)--(physical-retained);
    \begin{scope}[shift={(33,3.7)},oblique]
      \fill[activechild!14] \PhysicalDPath;
      \begin{scope}
        \clip \PhysicalDPath;
        \DrawPhysicalGridLines{fine}
        \DrawFinePhysicalGridLines{fine}
      \end{scope}
      \draw[region] \PhysicalDPath;
      \node[slabel] at (2.8,3.55) {$D$};
    \end{scope}
    \node[slabel,anchor=west] (sipg-label) at (42.2,1.1) {SIPG coupling};
    \draw[black!65,line width=0.5pt,shorten <=2pt,-{Latex[length=1.6mm,width=1.1mm]}]
      (sipg-label.west)--(physical-interface);

    \foreach \x in {3,11.6,20.2}{
      \draw[arrow] (\x,10.0)--(\x,7.0);
      \node[slabel] at (\x+1.0,8.5) {$G$};
    }
    \draw[arrow] (28.4,11.0)--(28.4,7.0);
    \node[slabel,anchor=west] at (29.1,8.5) {$G|_{\widehat C}$};
    \draw[arrow] (37.3,8.7)--(37.3,7.0);
    \node[slabel] at (38.3,7.85) {$G$};
  \end{tikzpicture}%
  }
  \caption{Local patch replacement on a single initial curved patch $\Omega$. (a) The eigenproblem is solved at level $\ell$ and the indicators are computed. (b) D\"orfler marking selects two supports (orange and blue), whose union defines the replacement region $D$ with box $\widehat C$. (c) The region $G^{-1}(D)$ is trimmed from the parent parameter domain, the parent knot vectors are retained on $\widehat\Omega^{\mathrm r}$ and the child mesh on $\widehat C$ is refined. (d) The  retained parent region $\Omega^{\mathrm r}$ and the child patch $D$ are coupled through SIPG. }
  \label{fig:patch-replacement-summary}
\end{figure}
\endgroup

\begin{remark}[\bf{Comparison with alternative refinement strategies}]
\label{rem:comparison-refinement}
In THB-spline methods~\cite{giannelli2012thb,wang2025hierarchical}, local refinement replaces coarse basis functions by finer ones from a nested hierarchy, while the truncation needed to restore the partition of unity leaves overlapping multilevel contributions in the refined region and requires admissibility conditions for optimal convergence rates~\cite{buffa2016complexity,buffa2017optimality}. In MR-IGA~\cite{takacs2025multiresolution}, a conforming coupling restricts the interface trace to a common coarse space, which may increase the number of patches needed to reach a given accuracy. By contrast, the present method replaces subregions by new patches, each carrying an independent tensor product spline space coupled through SIPG. As a result, basis functions of different levels do not overlap within a patch, and neighboring patches can use different mesh sizes without sharing a common interface space. This gives the method more flexibility in local refinement.
\end{remark}

Since the construction produces patches that each carry an independent tensor product spline space, the following two propositions follow directly from Proposition~\ref{prop:basis} and the knot insertion property~\eqref{eq:spline-nested}.

\begin{proposition}[\bf{Linear independence and partition of unity}]
\label{prop:basis-properties}
The updated family $\{b_\beta^{\ell+1}\}_{\beta\in\mathcal J^{\ell+1}}$ is linearly independent in $L^2(\Omega)$ and satisfies $\sum_{\beta\in\mathcal J^{\ell+1}} b_\beta^{\ell+1}(\mathbf{r})=1$ for any $\mathbf{r}\in\bigcup_{i=1}^{N^{\ell+1}}\Omega_i^{\ell+1}$.
\end{proposition}

\begin{proposition}[\bf{Nestedness}]
\label{prop:nestedness}
The discrete spaces generated by local patch replacement satisfy
\begin{equation}
\label{eq:nestedness}
V_h^\ell\subseteq V_h^{\ell+1}.
\end{equation}
\end{proposition}

\begin{remark}[\bf{Coefficient transfer}]
\label{rem:coefficient-transfer}
By the nestedness~\eqref{eq:nestedness}, the eigenfunctions computed at level~$\ell$ can be represented exactly in~$V_h^{\ell+1}$ through knot insertion. The transferred eigenfunctions provide suitable initial guesses for the eigensolver at level~$\ell+1$ and accelerate convergence. The details of this transfer are given in Appendix~\ref{app:coefficient-transfer}.
\end{remark}

\subsection{Kohn-Sham calculations}
\label{rem:kohn-sham}
We now apply the adaptive refinement procedure to full-potential Kohn-Sham calculations, where the effective potential depends on the electron density. The potential and density are given by
\begin{equation*}
V(\vr)=V_{\rm ext}(\mathbf r)+V_{\rm H}[\rho]+V_{\rm xc}[\rho],
\qquad
\rho(\mathbf r)=\sum_{j=1}^{N_{\rm occ}} |u_j(\mathbf r)|^2.
\end{equation*}
Here $V_{\rm ext}(\mathbf r)
=-\sum_{a=1}^{N_A}Z_a/|\mathbf r-\mathbf R_a|$ is the nuclear attraction potential, and $V_{\rm xc}[\rho]$ is the exchange-correlation potential.
For a given density $\rho$, the Hartree potential $V_{\rm H}[\rho]$,
which represents the classical electron-electron repulsion, is
obtained by solving
\begin{equation}
\label{eq:hartree}
-\Delta V_{\rm H}=4\pi\rho
\quad\text{in }\Omega,
\qquad
V_{\rm H}=g_\rho
\quad\text{on }\partial\Omega,
\end{equation}
where we approximate the boundary data $g_\rho$ by a multipole expansion~\cite{bao2012adaptive}.

The orbitals determine $\rho$, which in turn determines the effective potential. 
We resolve this coupling by a self-consistent
field (SCF) iteration~\cite{saad2010numerical}. 
At step $m$, we use the input density $\rho_{\rm in}^{(m)}$ to compute the Hartree
potential from~\eqref{eq:hartree} and evaluate the exchange-correlation potential. 
With the potential fixed, we compute the lowest $N_{\rm occ}$ eigenpairs of the linear problem
\begin{equation*}
\left(
-\frac12\Delta+V_{\rm ext}
+V_{\rm H}\bigl[\rho_{\rm in}^{(m)}\bigr]
+V_{\rm xc}\bigl[\rho_{\rm in}^{(m)}\bigr]
\right)u_{j,\rm out}^{(m)}
=
\lambda_{j,\rm out}^{(m)}u_{j,\rm out}^{(m)},
\qquad j=1,\ldots,N_{\rm occ}.
\end{equation*}
We form the output density from the resulting occupied orbitals and use optimal damping~\cite{cances2000outperform} and Pulay
DIIS~\cite{pulay1982improved} to obtain the next input density $\rho_{\rm in}^{(m+1)}$.

\begin{figure}[htbp]
  \centering
  \subfigure[Kohn-Sham mesh]{\includegraphics[width=0.4\textwidth]{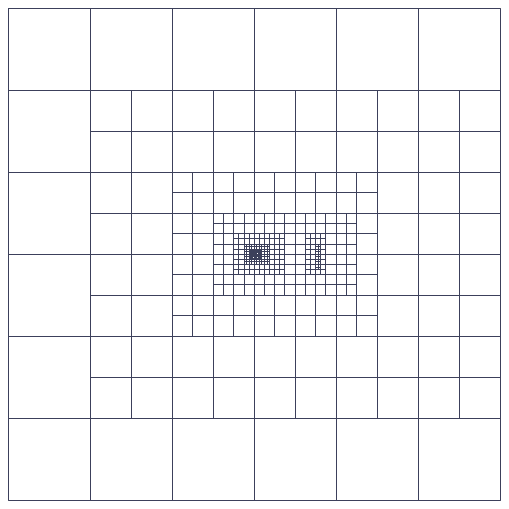}}\qquad
  \subfigure[Hartree mesh]{\includegraphics[width=0.4\textwidth]{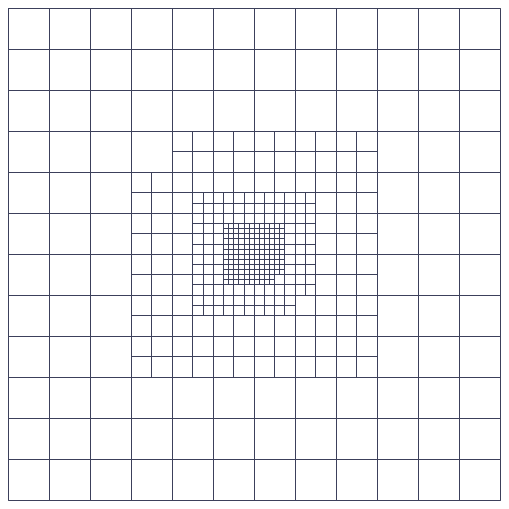}}
  \caption{Cross-sections at $z=0$ of the adaptive meshes for LiH. Panels (a) and (b) show the Kohn-Sham and Hartree meshes with comparable degrees of freedom, respectively.}
  \label{fig:lih-ks-hartree-meshes}
\end{figure}

The two problems solved at each SCF step have different spatial resolution requirements because the Kohn-Sham orbitals and the Hartree potential differ in regularity and far-field decay. 
The orbitals exhibit cusps at the nuclei and decay exponentially away from the molecule, so they require fine resolution primarily near the nuclei.
The Hartree potential is smoother near the nuclei and decays as $|\mathbf r|^{-1}$ in the far field, making refinement over a broader region useful. 
We therefore use separate adaptive meshes for the linearized Kohn-Sham eigenvalue problem and the Hartree Poisson equation~\cite{kuang2024chemical}.
Figure~\ref{fig:lih-ks-hartree-meshes} illustrates these refinement patterns for LiH at comparable numbers of degrees of freedom.
The Kohn-Sham mesh concentrates refinement near the two nuclei, while the Hartree mesh is refined over a larger region and has
smaller cells in the far field.

Refinement over this broader region can cause the number of Hartree degrees of freedom to grow faster than that of the Kohn-Sham problem.
The accuracy of the computed Hartree potential depends on both the
density obtained on the Kohn-Sham mesh and the Poisson discretization on the Hartree mesh. 
Once the Poisson discretization error is small compared with the error propagated from the approximate density, further Hartree mesh refinement adds computational cost with little gain in accuracy.

We therefore schedule Hartree mesh updates based on the relative size of the two spaces. Once both meshes are sufficiently resolved, we refine the Kohn-Sham mesh and retain the current Hartree mesh if $N_{\rm KS}^{\ell+1}\le N_{\rm H}^{\ell}$, with $N_{\rm KS}$ and $N_{\rm H}$ the degrees of freedom of the Kohn-Sham and Hartree spaces, respectively. Otherwise, the Hartree mesh is also refined using its own residual indicator. 

Table~\ref{tab:mesh-scheduling} gives the absolute total energy errors and the corresponding computational times with and without this criterion. The results show that the criterion achieves comparable accuracy at a significantly lower computational cost. This confirms the effectiveness of the proposed scheduling strategy. Incorporating this scheduling strategy, the complete adaptive procedure for the Kohn-Sham equations is summarized in Algorithm~\ref{alg:adaptive-dg-iga}.

\begin{table}[htbp]
\centering
\caption{Mesh scheduling for the Kohn-Sham and Hartree equations for LiH.}
\vspace{0.2cm}
\label{tab:mesh-scheduling}
\small
\setlength{\tabcolsep}{12pt}
\begin{tabular}{@{}lcrrcc@{}}
\toprule
Hartree refinement & $\ell$ & $N_{\rm KS}$ & $N_{\rm H}$ & $|E-E^{\text{DG}}|$ & Time (s) \\
\midrule
With criterion    & 11 & 41,425 & 67,571  & $3.27\times10^{-5}$ & 111 \\
Without criterion & 11 & 41,425 & 103,059 & $3.30\times10^{-5}$ & 241 \\
\addlinespace
With criterion    & 12 & 63,723 & 67,571  & $9.66\times10^{-6}$ & 142 \\
Without criterion & 12 & 63,723 & 144,961 & $1.00\times10^{-5}$ & 378 \\
\addlinespace
With criterion    & 13 & 86,979 & 102,617 & $2.33\times10^{-6}$ & 283 \\
Without criterion & 13 & 86,979 & 225,878 & $2.44\times10^{-6}$ & 622 \\
\bottomrule
\end{tabular}
\end{table}

\begin{algorithm}[htbp]
\algrenewcommand{\algorithmicrequire}{\textbf{Input:}}
\algrenewcommand{\algorithmicensure}{\textbf{Output:}}
\caption{ADG-IGA for the Kohn-Sham equations}
\label{alg:adaptive-dg-iga}
\begin{algorithmic}[1]
\Require Initial knot vectors, spline degree~$p$,
         marking parameter~$\theta$, maximum
         adaptive level~$\ell_{\max}$, number of initial
         levels~$\ell_0$ and SCF tolerance~$\varepsilon_{\rm SCF}$.
\Ensure Converged Kohn-Sham eigenpairs, total energy
        and the final patch partitions.
\For{$\ell=1,2,\ldots,\ell_{\max}$}
    \State Assemble the kinetic energy and mass
           matrices on $V_h^\ell$.
    \If{$\ell>1$}
        \State Transfer the eigenfunctions from
               $V_h^{\ell-1}$ to $V_h^\ell$
               by~\eqref{eq:knot-insertion-transfer}--\eqref{eq:initial-vectors}.
    \EndIf
    \State $m\gets 0$.
    \While{$m=0$ \textbf{or}
           $\|\rho_{\rm in}^{(m+1)}-\rho_{\rm in}^{(m)}\|
           \ge \varepsilon_{\rm SCF}$}
        \State $m\gets m+1$.
        \State Solve~\eqref{eq:hartree} on the Hartree mesh for $V_{\rm H}[\rho_{\rm in}^{(m)}]$.
        \State \textbf{Solve:}
               Compute the eigenpairs in $V_h^\ell$ with potential
               $V_{\rm ext}
               +V_{\rm H}[\rho_{\rm in}^{(m)}]
               +V_{\rm xc}[\rho_{\rm in}^{(m)}]$.
        \State Update $\rho_{\rm in}^{(m+1)}$ using
               optimal damping and Pulay DIIS.
    \EndWhile
    \State \textbf{Estimate:}
           Compute the indicators $\eta^\ell(\beta)$ and the total
           estimator $\eta_{\rm tot}^\ell$ 
           by~{\eqref{eq:support-indicator}-\eqref{eq:global-estimator}}.
    \If{$\ell<\ell_{\max}$}
        \State \textbf{Mark:}
               Select the marked index set $\mathcal M^\ell$
               by~\eqref{eq:dorfler}.
        \State \textbf{Refine:}
               Apply local patch replacement to
               construct $V_h^{\ell+1}$.
        \If{$\ell\le\ell_0$ \textbf{or} $N_{\rm KS}^{\ell+1}>N_{\rm H}^\ell$}
            \State Compute the Hartree indicators $\eta_{\rm H}^\ell(\beta)$.
            \State Refine the Hartree mesh by D\"orfler marking
                   and local patch replacement.
        \Else
            \State Retain the current Hartree mesh.
        \EndIf
    \EndIf
\EndFor
\end{algorithmic}
\end{algorithm}

\section{Trace-interior preconditioning}
\label{sec:trace-interior-preconditioning}
Local patch replacement introduces multiple mesh scales into the discrete system, and the SIPG penalty terms further deteriorate the conditioning of the Hamiltonian matrix~\cite{castillo2002performance}. An effective preconditioner must therefore account for both the multiscale structure and the penalty coupling. In what follows, we construct a trace-interior symmetric block Gauss-Seidel (TI-SGS) preconditioner that exploits the patch structure and retains the coupling between interior and trace variables. We suppress the adaptive level index~$\ell$ throughout this section.

\subsection{Trace-interior decomposition}
\label{subsec:trace-interior-decomposition}

The discrete eigenvalue problem~\eqref{eq:discrete-eigenproblem} takes the matrix form $HX = MX\Lambda$, where $H$ is the Hamiltonian matrix, $M$ is the mass matrix, the columns of~$X$ are the eigenvector coefficients and $\Lambda$ is the diagonal matrix of eigenvalues (see Appendix~\ref{subsec:matrix-assembly} for details of the assembly). For this generalized eigenvalue problem, the shifted matrix
\[
T_\tau = H - \tau M
\]
is positive definite when the shift~$\tau$ is chosen sufficiently small. The SIPG penalty terms introduce coupling that is confined to the basis functions with nonzero traces on the patch interfaces. To make this confinement explicit, we separate the penalty contribution from the shifted matrix
\[
T_\tau=T_{\tau}^0+P.
\]
Here $P$ denotes the matrix of the penalty term, and $T_{\tau}^0$ collects all remaining terms. The trace index set is then defined by the nonzero rows of $P$
\[
\mathcal J_\Gamma
=
\left\{
\beta\in\mathcal J_0:
\sum_{\alpha\in\mathcal J_0}
|P_{\beta\alpha}|>0
\right\},
\]
and the interior index set is its complement
$\mathcal J_I=\mathcal J_0\setminus\mathcal J_\Gamma$.
Basis functions indexed by $\mathcal J_\Gamma$ have nonzero traces on the interior interfaces, while those indexed by $\mathcal J_I$ vanish there.

Reordering the unknowns so that the interior indices come first yields
\[
T_\tau
\triangleq
\begin{pmatrix}
T_{II} & T_{I\Gamma}\\
T_{\Gamma I} & T_{\Gamma\Gamma}
\end{pmatrix}
=
\begin{pmatrix}
T_{II} & T_{I\Gamma}\\
T_{\Gamma I} & T_{\Gamma\Gamma}^{0}
\end{pmatrix}
+
\begin{pmatrix}
O & O\\
O & P_{\Gamma\Gamma}
\end{pmatrix}
,
\]
where $T_{\Gamma\Gamma}^{0}$ is the trace block of $T_{\tau}^0$. The penalty contribution is therefore entirely contained in $T_{\Gamma\Gamma}$.
We point out that the penalty splitting is used to identify the trace and interior indices, and that the preconditioner is constructed from the blocks of the full shifted matrix $T_\tau$.

Interior basis functions have zero jumps on patch interfaces.
Consequently, all SIPG interface terms vanish when both basis
functions are interior functions. Since the volume terms couple
only functions on the same patch, $T_{II}$ is block diagonal,
with one block per patch. An interior basis function can still
couple to a trace basis function on a neighboring patch through
the SIPG flux terms, which involve its normal derivative.
This structure motivates a preconditioner that solves the patch
interior systems independently and treats the trace unknowns jointly.

\subsection{Symmetric block Gauss-Seidel preconditioner}
\label{subsec:sgs-preconditioner}

Eliminating the interior variables from $T_\tau$ produces the Schur complement
\[
S_\tau
=
T_{\Gamma\Gamma}
-
T_{\Gamma I}T_{II}^{-1}T_{I\Gamma}.
\]
The corresponding exact symmetric factorization is
\[
T_\tau
=
L_\tau
\begin{pmatrix}
T_{II} & O\\
O & S_\tau
\end{pmatrix}
L_\tau^{\mathsf T},
\qquad
L_\tau
=
\begin{pmatrix}
I & O\\
T_{\Gamma I}T_{II}^{-1} & I
\end{pmatrix}.
\]

\begin{figure}[!htb]
  \centering
  \subfigure[]{\includegraphics[width=0.46\textwidth]{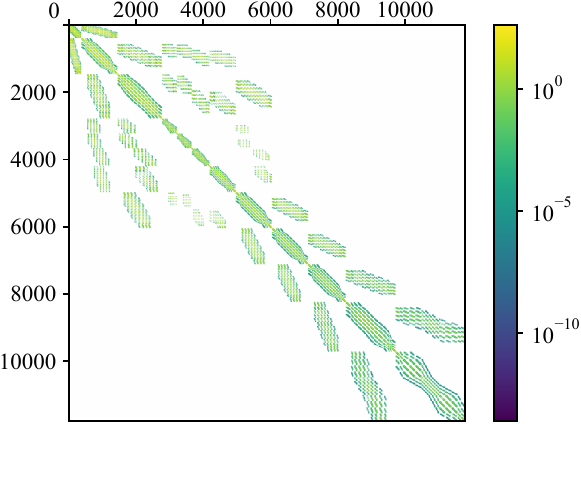}}\hfill
  \subfigure[]{\includegraphics[width=0.46\textwidth]{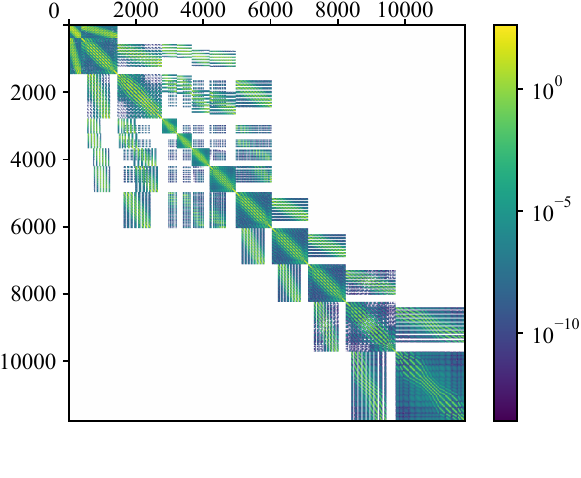}}
  \caption{Sparsity patterns of (a) $T_{\Gamma\Gamma}$ and
  (b) $S_\tau$ for the methane problem in Example~3 with
  $p=3$ at the first SCF step of adaptive level $\ell=8$.}
  \label{fig:trace-schur-sparsity}
\end{figure}

Forming $S_\tau$ explicitly would couple the trace variables through the patch interiors, increasing both matrix fill and storage requirements. To avoid this cost, we approximate $S_\tau$ by the already assembled sparse trace block $T_{\Gamma\Gamma}$ in the block diagonal factor. The resulting trace-interior symmetric block Gauss-Seidel (TI-SGS) preconditioner takes the form
\[
\begin{aligned}
Z_\tau
&=
L_\tau
\begin{pmatrix}
T_{II} & O\\
O & T_{\Gamma\Gamma}
\end{pmatrix}
L_\tau^{\mathsf T}
=
\begin{pmatrix}
T_{II} & T_{I\Gamma}\\
T_{\Gamma I} &
T_{\Gamma\Gamma}
+
T_{\Gamma I}T_{II}^{-1}T_{I\Gamma}
\end{pmatrix}.
\end{aligned}
\]
Since $T_{II}$ and $T_{\Gamma\Gamma}$ are principal submatrices of the positive definite matrix~$T_\tau$, they are also positive definite. As $L_\tau$ is nonsingular, it follows that $Z_\tau$ is positive definite. Figure~\ref{fig:trace-schur-sparsity} compares $T_{\Gamma\Gamma}$ and $S_\tau$ for the methane problem in Section~\ref{sec:numerical-results}. It is observed that  $T_{\Gamma\Gamma}$ retains the dominant entries of the Schur complement $S_\tau$, while the additional entries from interior elimination are several orders of magnitude smaller. This confirms that $T_{\Gamma\Gamma}$ provides an effective approximation to $S_\tau$.

Applying $Z_\tau^{-1}$ requires solving with $T_{II}$ and $T_{\Gamma\Gamma}$. Because $T_{II}$ is block diagonal, each patch interior can be solved independently. For $T_{\Gamma\Gamma}$, we reorder the unknowns by nested dissection~\cite{hendrickson1998improving} to reduce fill-in and compute an exact sparse Cholesky factorization.

\begin{figure}[htbp]
  \centering
  \subfigure[]{\includegraphics[width=0.32\textwidth]{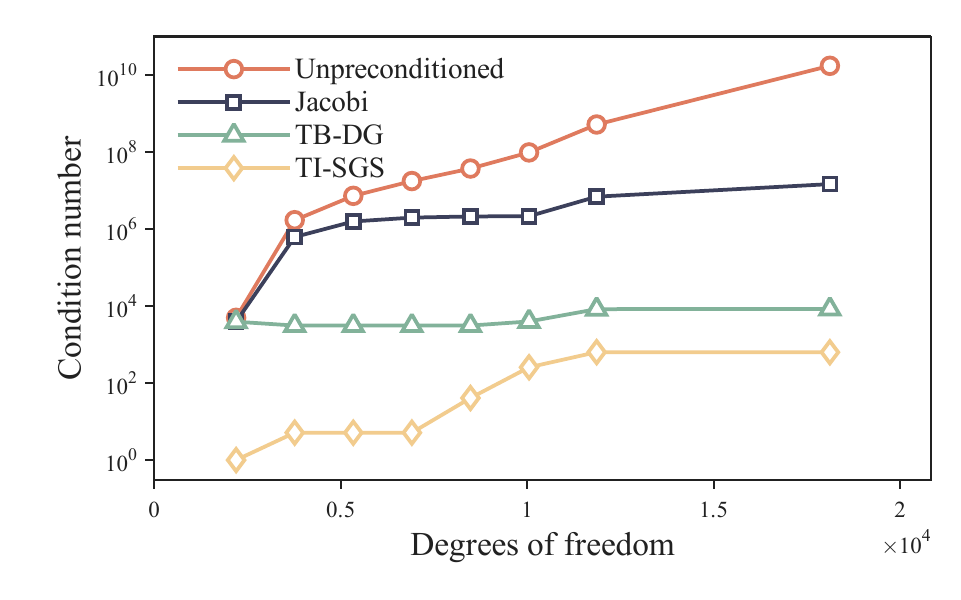}}\hfill
  \subfigure[]{\includegraphics[width=0.32\textwidth]{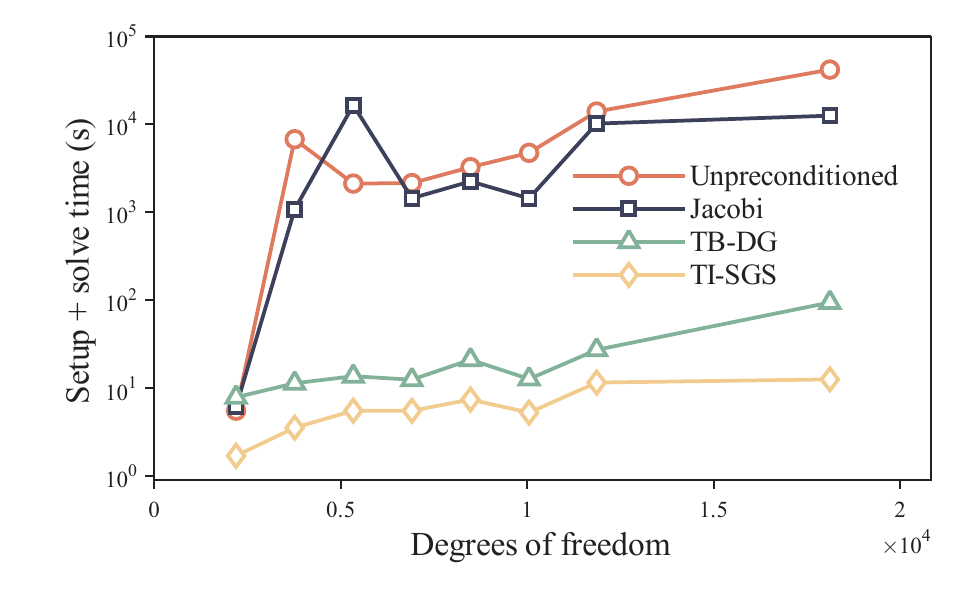}}\hfill
  \subfigure[]{\includegraphics[width=0.32\textwidth]{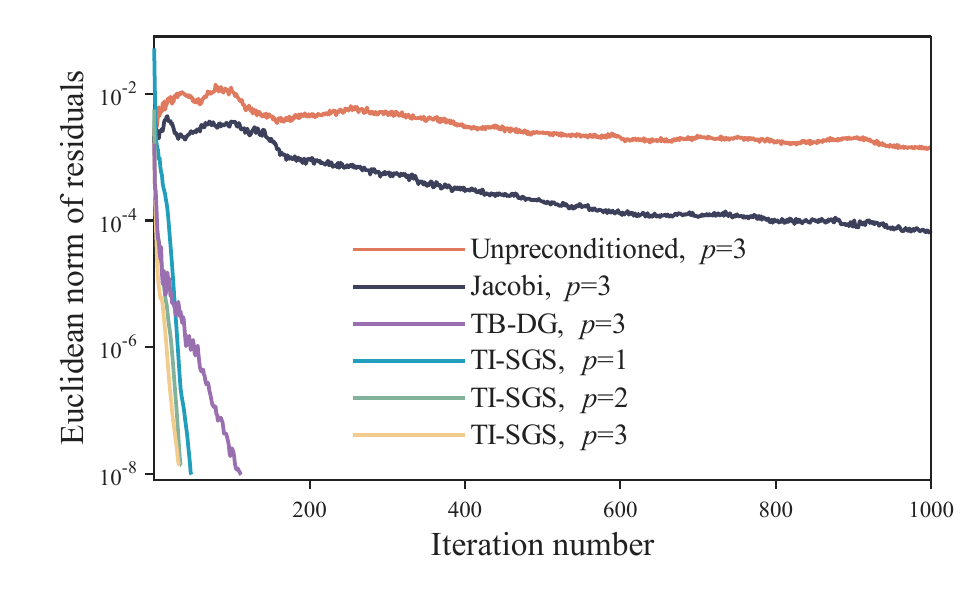}}
  \caption{Comparison of the unpreconditioned system, Jacobi, TB-DG, and TI-SGS preconditioning: (a) condition numbers and (b) total solution time, including preconditioner setup and eigensolver time  for $p=3$. Panel (c) shows the convergence of the residual norm during the iterative eigensolve.}
  \label{fig:preconditioner-comparison}
\end{figure}

To assess the effectiveness of TI-SGS, Figure~\ref{fig:preconditioner-comparison} compares it with the unpreconditioned system, Jacobi preconditioning, and the TB-DG preconditioner~\cite{lai2026hybrid} for the methane problem in Example~3. 
The TB-DG preconditioner also treats the trace block but scales the interior variables diagonally.
In panel~(a), the condition numbers without preconditioning and with Jacobi grow rapidly under refinement, whereas TI-SGS keeps them below $10^3$. 
Panel~(b) further shows that TI-SGS leads to substantially lower computational costs.
Panel~(c) also illustrates the rapid convergence of the TI-SGS preconditioned eigensolver. It is obvious that the preconditioned eigensolver drives the residuals to the order of~$10^{-8}$ within about~$50$ iterations, while the 
unpreconditioned and Jacobi iterations decrease slowly at approximately~$10^{-3}$ and~$10^{-4}$, respectively, after~$1000$ iterations. Notably, this convergence behavior is not sensitive to the polynomial degree $p$. Compared with TB-DG at $p=3$, TI-SGS yields a smaller condition number and fewer iterations. These results demonstrate that TI-SGS substantially improves conditioning and accelerates the iterative eigensolve.

\section{Numerical experiments}
\label{sec:numerical-results}

In this section, we present numerical experiments for electronic structure problems. These experiments illustrate the effectiveness of the proposed ADG-IGA method and assess its computational efficiency. Throughout the experiments, the generalized eigenvalue problems are solved using the eigensolver LOBPCG~\cite{knyazev2001toward}. 
Reference solutions are computed by the ADG-IGA method on sufficiently fine discretizations. The implementation code is available at~\cite{adgiga2026}.

\vskip 0.5cm

\noindent{\bf Example 1 (3D linear problem for a single-atom system).} We first consider a three-dimensional linear eigenvalue problem: find $\lambda\in\mathbb{R}$ and $u\in H^1_{0}(\Omega)$ with $\|u\|_{L^2(\Omega)}=1$ such that
\begin{equation*}
	\left(-\frac12\Delta-\frac{1}{|\mathbf r|}\right)u
	=\lambda u \quad\text{in }\Omega,
\end{equation*}
where $\Omega=(-2,2)^3$. 

\begin{figure}[htbp]
  \centering
  \subfigure[]{\includegraphics[width=0.485\textwidth]{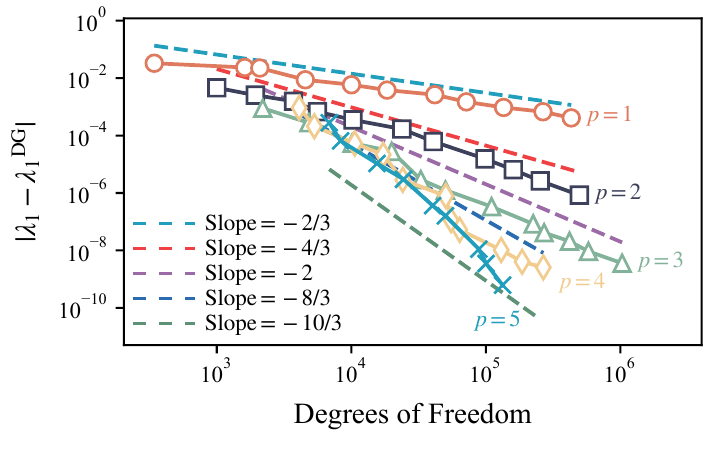}}\hfill
  \subfigure[]{\includegraphics[width=0.485\textwidth]{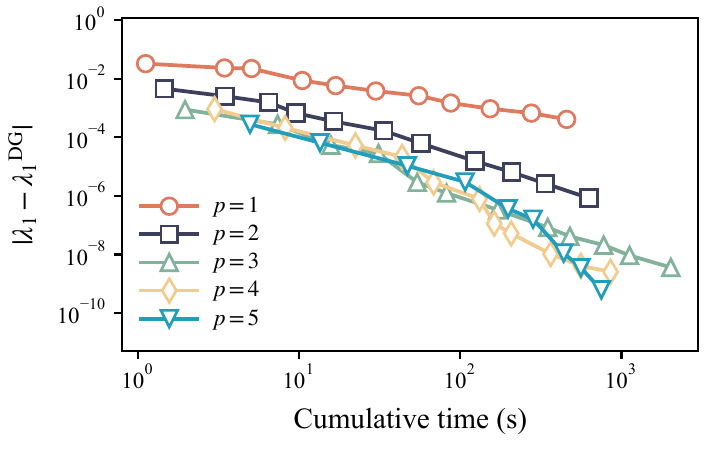}}
  \caption{(Example 1) Convergence of the first eigenvalue for different polynomial degrees: (a) error with respect to the degrees of freedom; (b) error with respect to the cumulative time.}
  \label{fig:ex2-energy}
\end{figure}

Figure~\ref{fig:ex2-energy}~(a) shows the convergence of the eigenvalue error for different polynomial degrees.
On the finer meshes, the errors decay at rates comparable to the optimal convergence rate $N_{h}^{-2p/3}$, where $N_h$ denotes the degrees of freedom. In particular, higher-degree splines achieve smaller errors at comparable degrees of freedom, illustrating the benefit of combining high-order approximation with local refinement. To assess computational efficiency, Figure~\ref{fig:ex2-energy}~(b) shows the corresponding cumulative time. The advantage of higher-degree splines becomes more pronounced at smaller error levels. In particular, the quartic and quintic approximations reach errors below $10^{-8}$ in less time than the cubic approximation.

\begin{figure}[htbp]
  \centering
  \subfigure[$p=1$]{\includegraphics[width=0.32\textwidth]{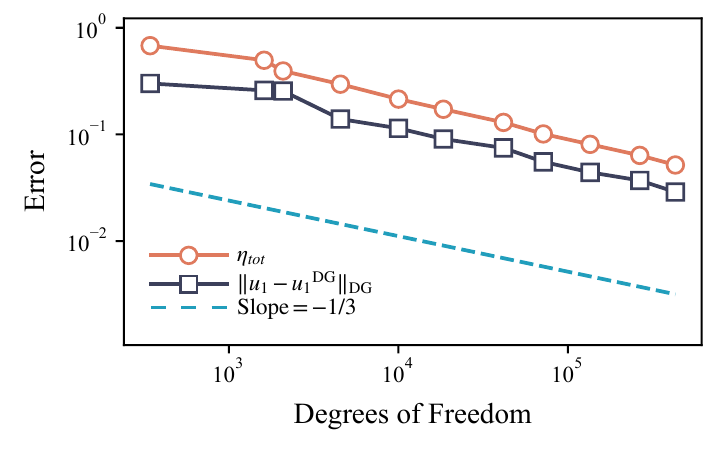}}\hfill
  \subfigure[$p=2$]{\includegraphics[width=0.32\textwidth]{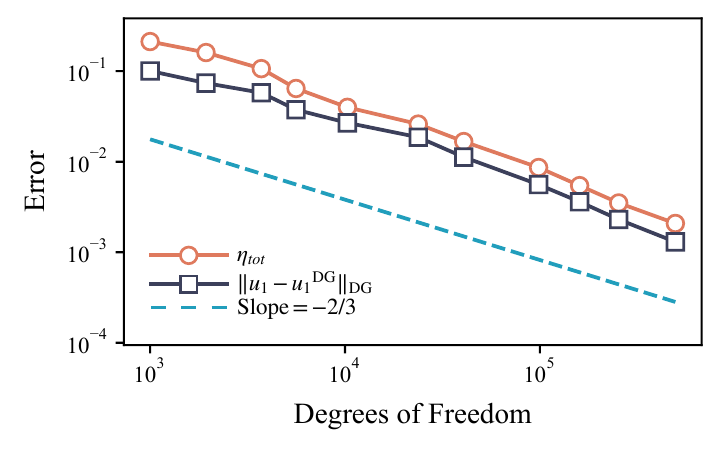}}\hfill
  \subfigure[$p=3$]{\includegraphics[width=0.32\textwidth]{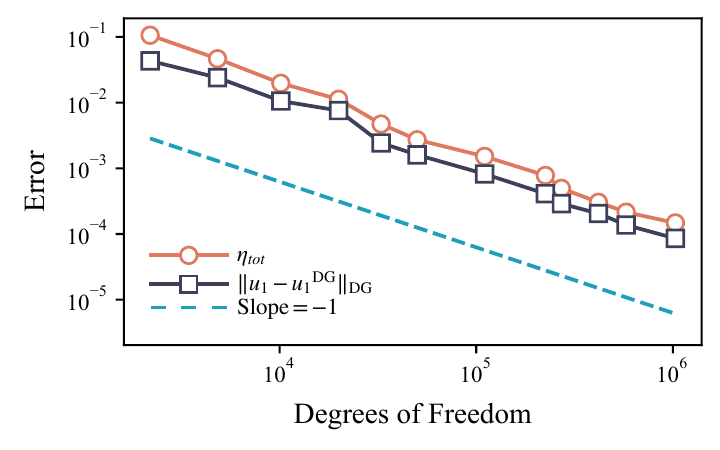}}\\[0.5em]
  \makebox[\textwidth][c]{%
    \subfigure[$p=4$]{\includegraphics[width=0.32\textwidth]{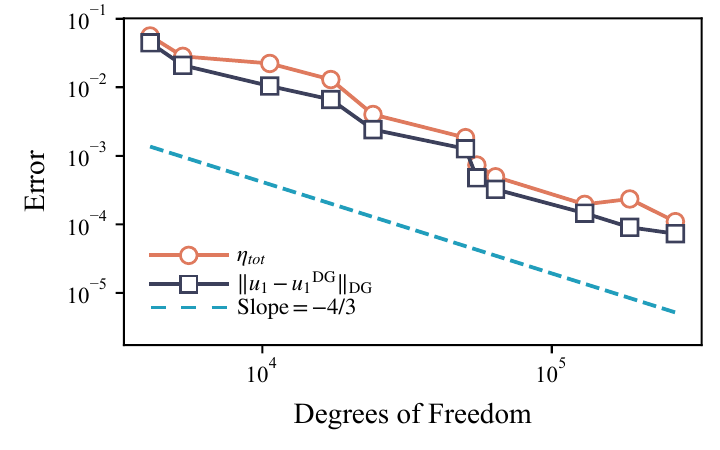}}%
    \hspace{0.02\textwidth}%
    \subfigure[$p=5$]{\includegraphics[width=0.32\textwidth]{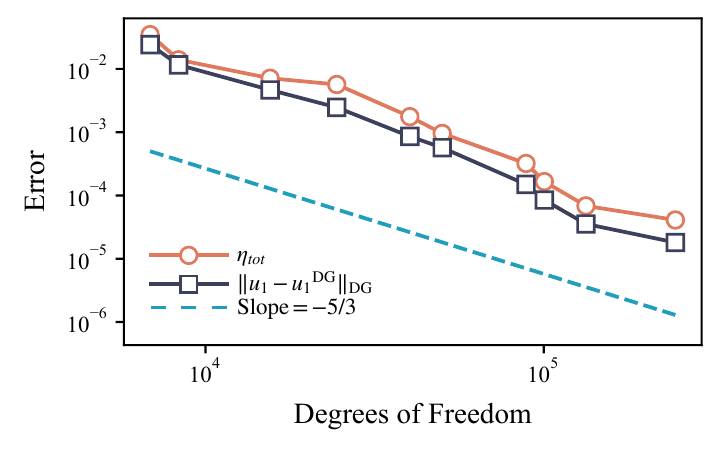}}%
  }
  \caption{(Example 1) Convergence of the residual estimator and the eigenfunction error in the DG norm.}
  \label{fig:ex2-dg}
\end{figure}

We next examine the residual estimator with the eigenfunction error in Figure~\ref{fig:ex2-dg}. The estimator follows the decay of the DG error, and both quantities exhibit convergence behavior consistent with the optimal convergence rate $N_h^{-p/3}$. These results demonstrate the effectiveness of the residual estimator in guiding adaptive refinement.

To examine the balance between accuracy and computational cost, we compare  uniform IGA, DG-IGA~\cite{li2025dgiga}, multi-resolution IGA (MR-IGA)~\cite{takacs2025multiresolution}, adaptive THB-IGA~\cite{giannelli2012thb}, and the proposed ADG-IGA.
In these comparisons, uniform IGA uses Jacobi preconditioning, DG-IGA the TB-DG preconditioner~\cite{lai2026hybrid}, MR-IGA the IETI-DP solver with scaled Dirichlet preconditioning~\cite{takacs2026ieti}, THB-IGA the elliptic preconditioner $K+M$~\cite{bao2012adaptive} and ADG-IGA the TI-SGS preconditioner of Section~\ref{sec:trace-interior-preconditioning}.

\begin{figure}[htbp]
  \centering
  \makebox[\textwidth]{%
    \makebox[0.33\textwidth]{$p=2$}\hfill
    \makebox[0.33\textwidth]{$p=3$}\hfill
    \makebox[0.33\textwidth]{$p=4$}%
  }\par
  \subfigure[]{\makebox[\textwidth]{%
    \includegraphics[width=0.32\textwidth]{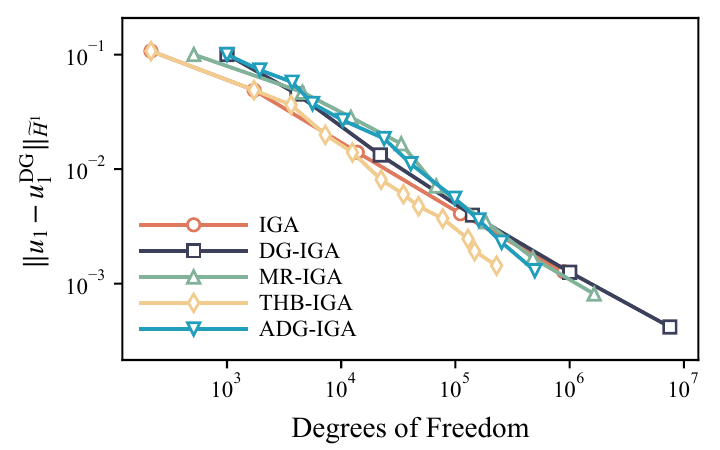}\hfill
    \includegraphics[width=0.32\textwidth]{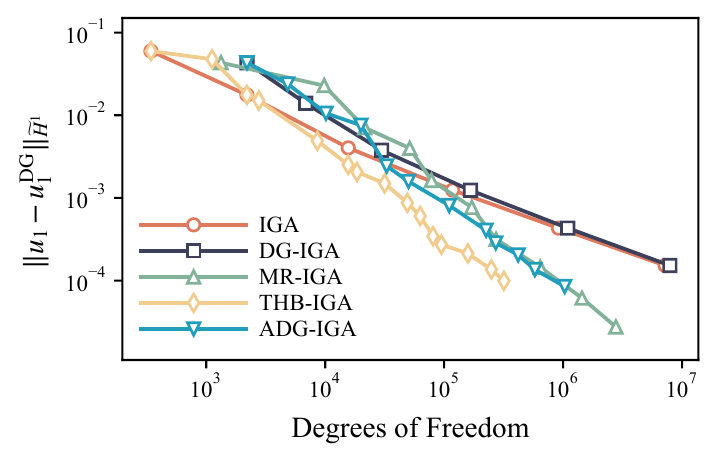}\hfill
    \includegraphics[width=0.32\textwidth]{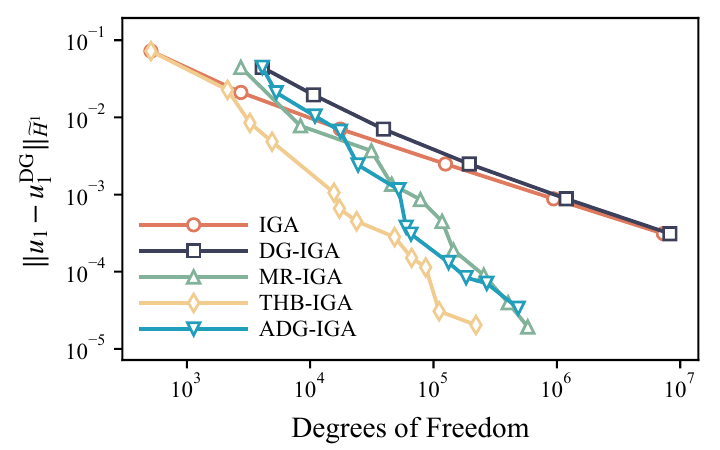}%
  }}\par
  \subfigure[]{\makebox[\textwidth]{%
    \includegraphics[width=0.32\textwidth]{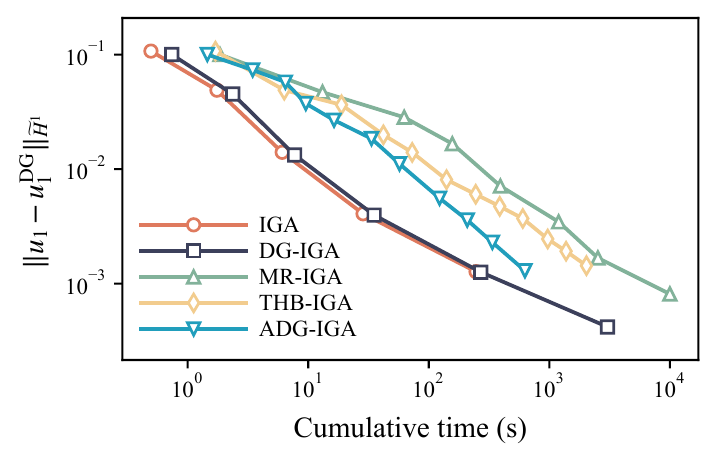}\hfill
    \includegraphics[width=0.32\textwidth]{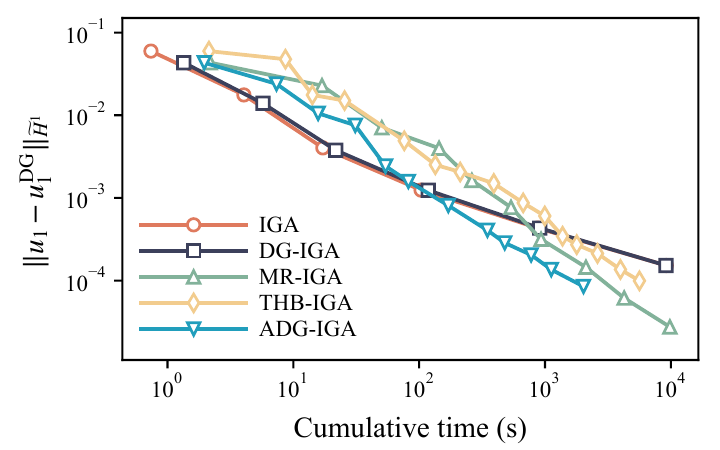}\hfill
    \includegraphics[width=0.32\textwidth]{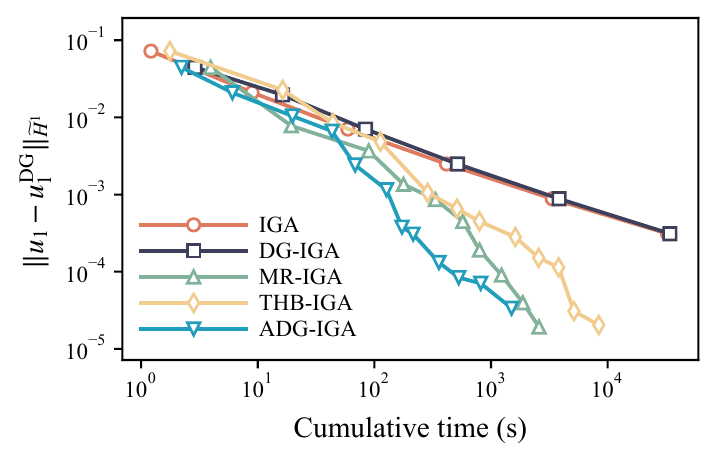}%
  }}
  \caption{(Example 1) Comparison of eigenfunction errors for different polynomial degrees with respect to (a) degrees of freedom and (b) cumulative time.}
  \label{fig:ex2-p4-comparison}
\end{figure}

Figure~\ref{fig:ex2-p4-comparison} (a) compares the eigenfunction error in the broken $H^1$ norm with respect to degrees of freedom for $p=2,3,4$. At $p=2$, all five methods yield comparable convergence results. Since $u_1\in H^{5/2-\varepsilon}$ near the nuclei~\cite{maday2019regularity}, uniform refinement converges at about the rate $N_h^{-1/2}$, which is only slightly lower than the optimal convergence rate $N_h^{-2/3}$. The benefit grows with the polynomial degree. At $p=4$, all three adaptive methods reach a prescribed accuracy with far fewer degrees of freedom than DG-IGA. The same error is shown with respect to cumulative time in Figure~\ref{fig:ex2-p4-comparison} (b). At low polynomial degree, DG-IGA requires less cumulative time than the adaptive methods owing to the overhead of adaptive refinement. For higher polynomial degrees, ADG-IGA achieves the shortest
cumulative time among all five methods, because its independent tensor product patches allow patchwise assembly and local solves in TI-SGS. Although THB-IGA requires the fewest degrees of freedom for a given accuracy, its single global space results in the largest cumulative time, while MR-IGA lies between the two owing to the increased interface complexity from dyadic patch refinement.

\begin{figure}
  \centering
  \subfigure[DG-IGA]{\includegraphics[height=0.24\textwidth]{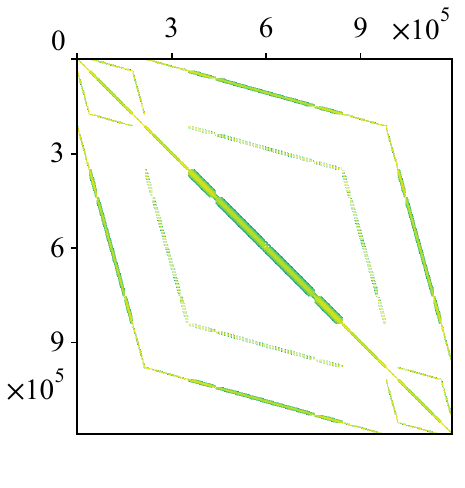}}\hfill
  \subfigure[MR-IGA]{\includegraphics[height=0.24\textwidth]{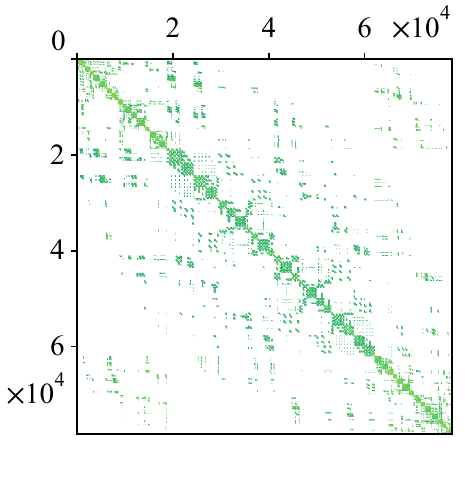}}\hfill
  \subfigure[THB-IGA]{\includegraphics[height=0.24\textwidth]{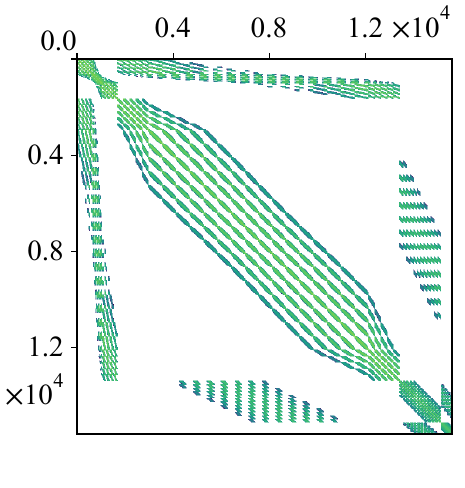}}\hfill
  \subfigure[ADG-IGA]{\includegraphics[height=0.24\textwidth]{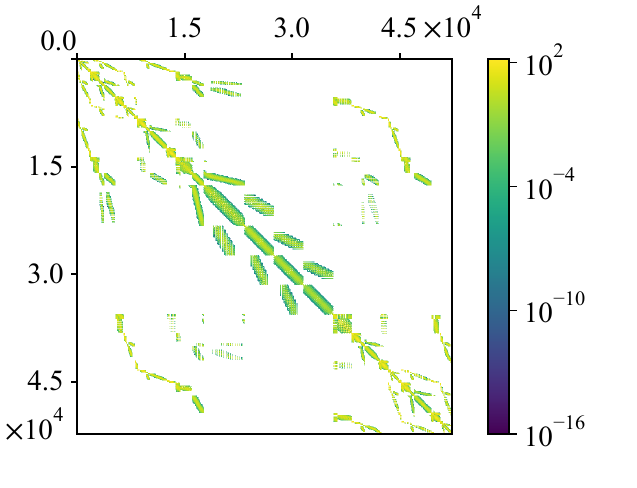}}
  \caption{(Example 1) Sparsity patterns of the Hamiltonian matrix $H$
  with nonzero fractions of $ 0.05\%$, $0.42\%$, $4.22\%$, and $1.00\%$ for (a)--(d), respectively.}
  \label{fig:ex2-sparsity}
\end{figure}

The sparsity patterns in Figure~\ref{fig:ex2-sparsity} further illustrate these structural differences. ADG-IGA retains the standard tensor product form in its patch blocks with off-diagonal entries confined to the interface coupling, a structure directly exploited by the TI-SGS preconditioner. These results demonstrate that ADG-IGA achieves the best balance of accuracy and computational efficiency among all five methods.

\vskip 0.5cm

\noindent{\bf Example 2 (3D simulation for a LiH molecule).} In this example, we consider the Kohn-Sham
equations for a LiH molecule:
find $\lambda\in\mathbb R$ and $u\in H_0^1(\Omega)$ with $\|u\|_{L^2(\Omega)}=1$ such that
\begin{equation}
	\left(-\frac12\Delta+V_{\rm ext}
	+V_{\rm H}[\rho]+V_{\rm xc}[\rho]\right)u
	=\lambda u
	\quad\text{in }\Omega.
	\label{eq:example3-problem}
\end{equation}
Here, the computational domain is $\Omega=(-12,12)^3$.
Four electrons occupy two doubly occupied orbitals 
and the electron density is given by
\begin{equation*}
	\rho(\mathbf r)=2\sum_{j=1}^{2}|u_j(\mathbf r)|^2.
\end{equation*}
The external potential represents the nuclear Coulomb
attraction and takes the form
\begin{equation*}
	V_{\rm ext}(\mathbf r)
	=-\frac{3}{|\mathbf r-\mathbf R_1|}
	-\frac{1}{|\mathbf r-\mathbf R_2|},
\end{equation*}
where $\mathbf R_1=(0,0,0)$ and $\mathbf R_2=(R,0,0)$
are the positions of the lithium and hydrogen nuclei,
respectively, with $R\approx3.014$ bohr.
The Hartree potential is given by solving \eqref{eq:hartree}.
For the exchange-correlation potential $V_{\rm xc}[\rho]$, we adopt the local density approximation (LDA) with the Perdew-Zunger parametrization~\cite{perdew1981self}. 
The total energy is given by
\begin{equation}
E
={}
\sum_{j=1}^{2}
\int_\Omega |\nabla u_j|^2\,\mathrm d\mathbf r
+
\int_\Omega V_{\rm ext}\rho\,\mathrm d\mathbf r
+
\frac12
\int_\Omega V_{\rm H}[\rho]\rho\,\mathrm d\mathbf r
+
\int_\Omega
\epsilon_{\rm xc}(\rho)\rho\,\mathrm d\mathbf r
+
\frac{3}{R},
\label{eq:lih-total-energy}
\end{equation}
where $\epsilon_{\rm xc}(\rho)$ is the exchange-correlation energy per electron and $3/R$ is the nuclear repulsion energy.

\begin{figure}[htbp]
  \centering
  \subfigure[$p=1$]{\includegraphics[width=0.32\textwidth]{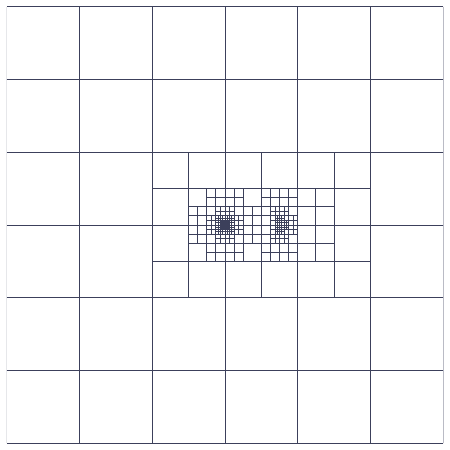}}\hfill
  \subfigure[$p=2$]{\includegraphics[width=0.32\textwidth]{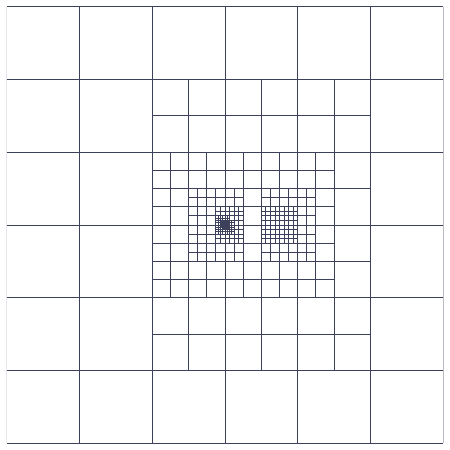}}\hfill
  \subfigure[$p=3$]{\includegraphics[width=0.32\textwidth]{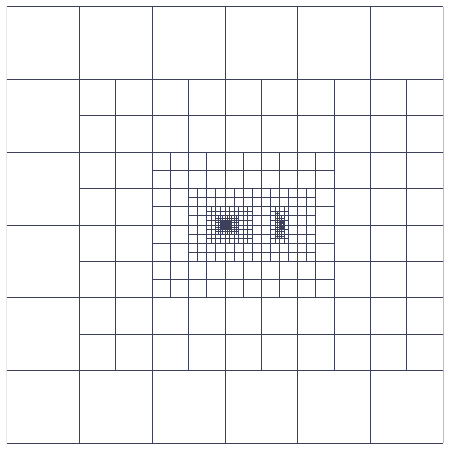}}
  \caption{(Example 2) Cross-sections at $z=0$ of the adaptive meshes ($\ell=10$) for the LiH molecule.}
  \label{fig:ex3-meshes}
\end{figure}

\begin{figure}[htbp]
  \centering
  \subfigure[]{\includegraphics[width=0.48\textwidth]{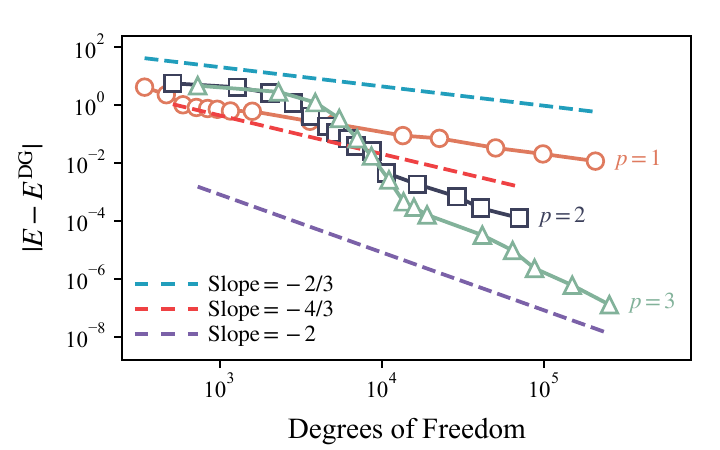}}\hfill
  \subfigure[]{\includegraphics[width=0.48\textwidth]{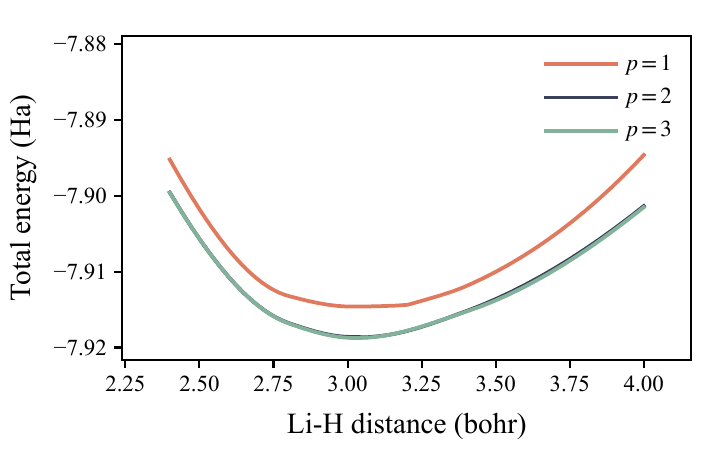}}
  \caption{(Example 2) (a) Convergence of the absolute total energy error.
  	(b) Total energy of LiH with respect to the Li-H
  	distance.}
  \label{fig:ex3-energy}
\end{figure}

Figure~\ref{fig:ex3-meshes} shows the adaptive mesh sections at $\ell=10$ for $p=1,2,3$. Refinement concentrates around the two nuclei, particularly the lithium nucleus at $\mathbf R_1$, while the surrounding region remains coarse. The convergence of the absolute total energy error is presented in Figure~\ref{fig:ex3-energy} (a). On the finer meshes, the errors decay at rates comparable to the optimal convergence rate $N_{\rm KS}^{-2p/3}$, and higher-degree splines achieve smaller errors at comparable  degrees of freedom.

We next examine the total energy with respect to the Li-H distance in Figure~\ref{fig:ex3-energy} (b). The quadratic and cubic curves nearly coincide, with sampled minima at $3.0438$ and $3.0305$ bohr. These values differ from the experimental equilibrium bond length of ~\cite{huberherzbergNIST} by approximately $0.94\%$ and $0.50\%$, respectively. These results demonstrate that our method accurately
predicts the equilibrium structure of LiH.

\begin{figure}[htbp]
  \centering
  \subfigure[$p=1$]{\includegraphics[width=0.32\textwidth]{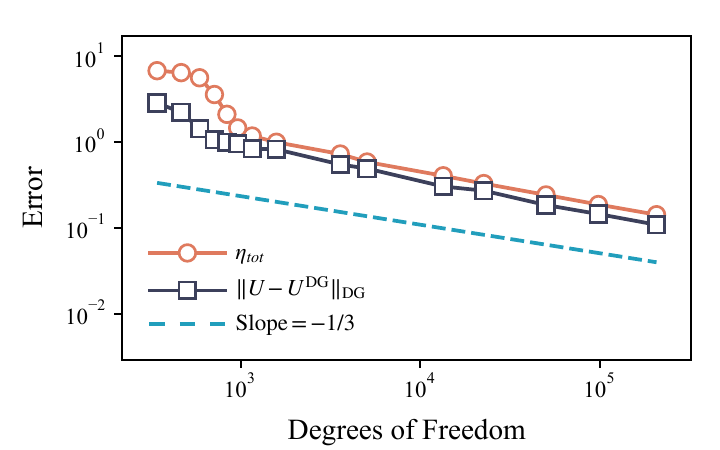}}\hfill
  \subfigure[$p=2$]{\includegraphics[width=0.32\textwidth]{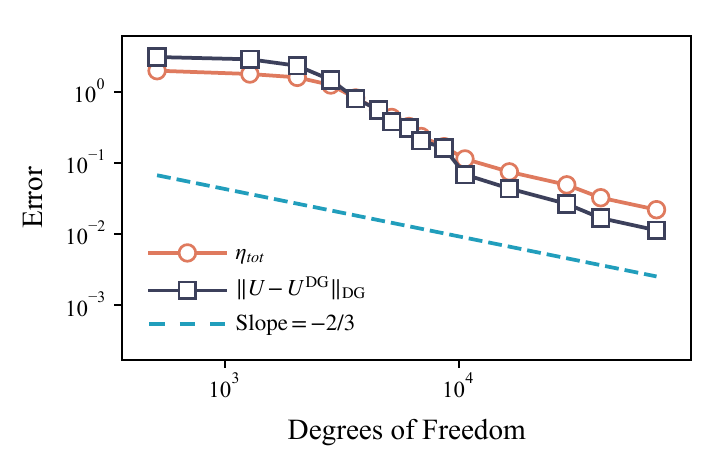}}\hfill
  \subfigure[$p=3$]{\includegraphics[width=0.32\textwidth]{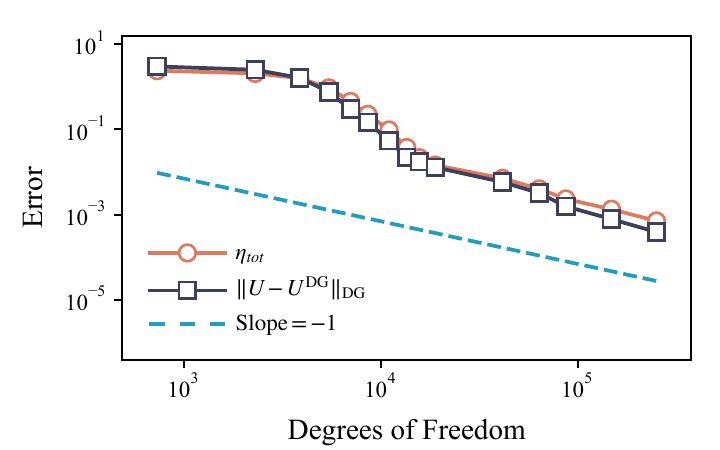}}
  \caption{(Example 2) Convergence of the residual estimator
  $\eta_{tot}$
  	and the DG error
  	$\|U-U^{\mathrm{DG}}\|_{\mathrm{DG}}
  	=\left(\sum_{j=1}^{2}
  	\|u_j-u_j^{\mathrm{DG}}\|_{\mathrm{DG}}^2\right)^{1/2}$.}
  \label{fig:ex3-dg}
\end{figure}

\begin{figure}[htbp]
  \centering
  \subfigure[]{\includegraphics[width=0.48\textwidth]{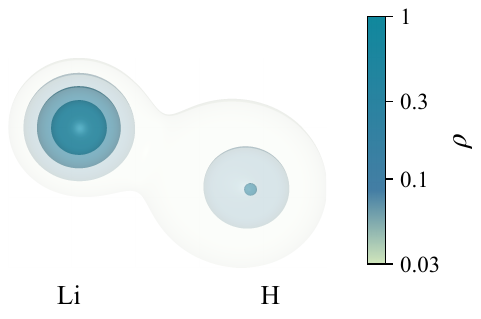}}\hfill
  \subfigure[]{\includegraphics[width=0.49\textwidth]{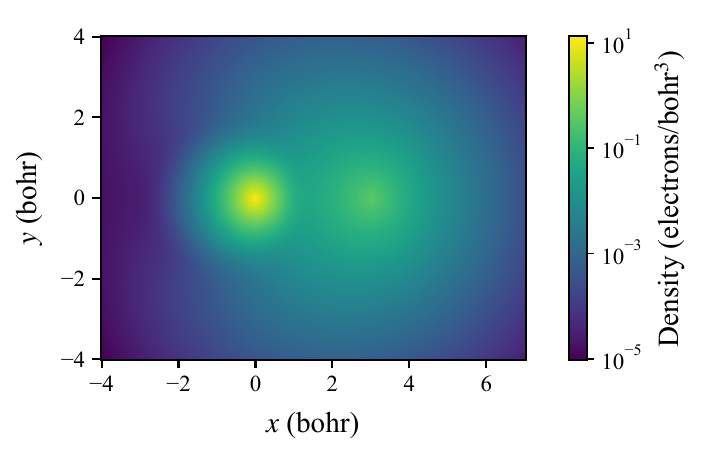}}
  \caption{(Example 2) Total electron density of LiH 
  	(a) cutaway isosurfaces and (b) the section at $z=0$.}
  \label{fig:ex3-density}
\end{figure}

For a repeated eigenvalue, different orthonormal bases of the same
eigenspace are related by an orthogonal transformation. We therefore
align the computed occupied orbitals with the reference orbitals in
$L^2(\Omega)$ before evaluating the DG errors reported below.
Figure~\ref{fig:ex3-dg} compares the residual estimator with the occupied-space DG error in the DG norm. Both quantities decay at the optimal convergence rate~$N_{\rm KS}^{-p/3}$, confirming the effectiveness of the estimator in the nonlinear setting. The total electron density is displayed in Figure~\ref{fig:ex3-density}. It is observed that the electron density concentrates strongly near the nuclei, particularly near the lithium nucleus, and decays rapidly away from the molecule.

\begin{figure}[htbp]
  \centering
  \subfigure[]{\includegraphics[width=0.48\textwidth]{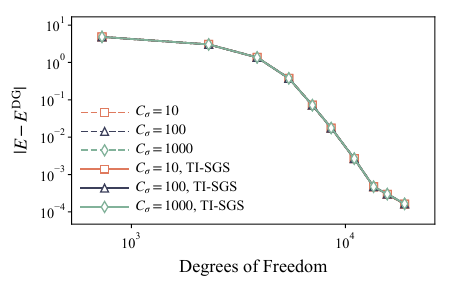}}\hfill
  \subfigure[]{\includegraphics[width=0.48\textwidth]{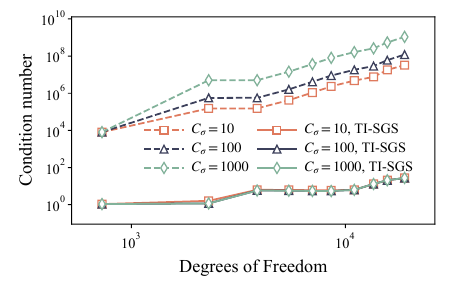}}
  \caption{(Example 2) Effect of the penalty parameter $C_\sigma$
  for $p=3$: (a) the absolute total energy error
  and (b) condition numbers.}
  \label{fig:ex3-penalty}
\end{figure}

The influence of the penalty parameter is examined in Figure~\ref{fig:ex3-penalty}. Panel~(a) shows similar convergence of the total energy errors for different values of $C_\sigma$, with nearly coincident curves obtained with and without TI-SGS.
In panel~(b), the unpreconditioned condition numbers grow rapidly with refinement and $C_\sigma$, whereas TI-SGS keeps them small and nearly independent of $C_\sigma$. These results demonstrate that ADG-IGA with TI-SGS combines accurate energy approximations with robust preconditioning for large penalty parameters.

\begin{figure}[htbp]
  \centering
  \subfigure[$p=1$]{\includegraphics[width=0.32\textwidth]{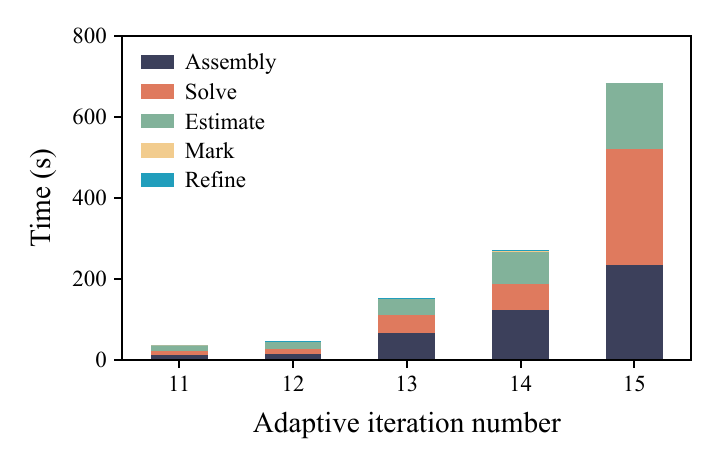}}\hfill
  \subfigure[$p=2$]{\includegraphics[width=0.32\textwidth]{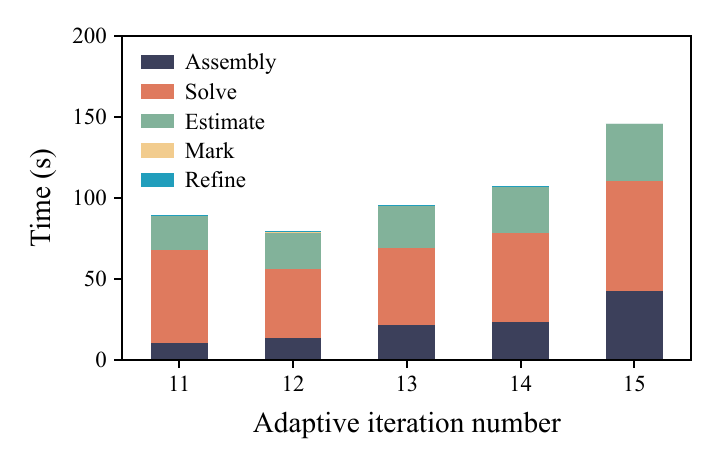}}\hfill
  \subfigure[$p=3$]{\includegraphics[width=0.32\textwidth]{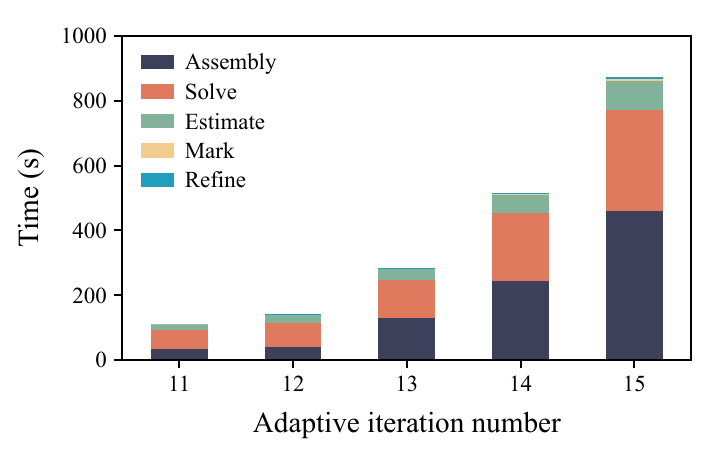}}
  \caption{(Example 2) Computational time for the five stages of the last five adaptive iterations.}
  \label{fig:ex3-time}
\end{figure}

Finally, Figure~\ref{fig:ex3-time} reports the computational
time for the five stages of ADG-IGA with TI-SGS preconditioning. Matrix assembly and the eigenvalue computation account for most of the cost, whereas marking and refinement require relatively little additional time.

\vskip 0.5cm

\noindent{\bf Example 3 (Simulation of a methane molecule).}
As a further molecular test, we consider the 
Kohn-Sham problem~\eqref{eq:example3-problem} for a methane
molecule in the domain $\Omega=(-10,10)^3$.
The ten electrons occupy five doubly occupied orbitals,
and the electron density is given by
\begin{equation*}
	\rho(\mathbf r)=2\sum_{j=1}^{5}|u_j(\mathbf r)|^2.
\end{equation*}
The external potential takes the form
\begin{equation*}
	V_{\rm ext}(\mathbf r)
	=-\frac{6}{|\mathbf r-\mathbf R_1|}
	-\sum_{a=2}^{5}\frac{1}{|\mathbf r-\mathbf R_a|}.
\end{equation*}
The carbon nucleus is located at $\mathbf R_1=(0,0,0)$,
while the four hydrogen nuclei form a regular tetrahedron
with positions
\begin{equation*}
	\{\mathbf R_a\}_{a=2}^{5}
	=\{(c,c,c),(c,-c,-c),(-c,c,-c),(-c,-c,c)\},
\end{equation*}
where $c=2.08/\sqrt3$ bohr.
The Hartree and exchange-correlation potentials are the same as in Example~2.

\begin{figure}[htbp]
  \centering
  \subfigure[]{\includegraphics[width=0.30\textwidth]{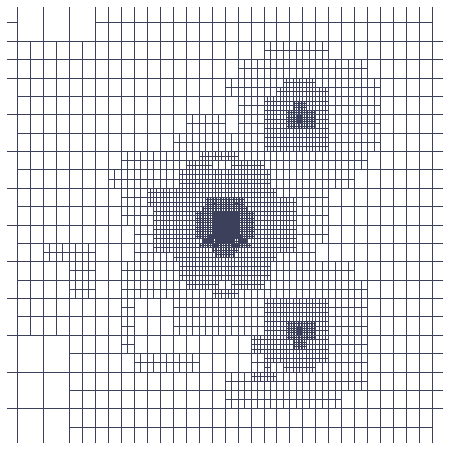}}\hfill
  \subfigure[]{\includegraphics[width=0.30\textwidth]{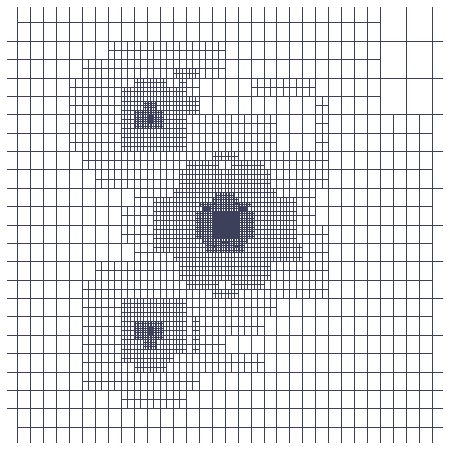}}\hfill
  \subfigure[]{\includegraphics[width=0.37\textwidth]{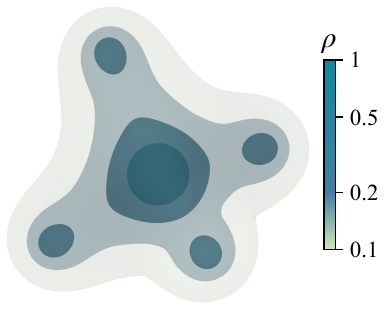}}
  \caption{(Example 3) Local adaptive mesh sections and total electron density of methane: (a) and (b) mesh sections in the planes $y=z$ and $y=-z$, respectively, and (c) density isosurfaces.}
  \label{fig:ex4-spatial}
\end{figure}

\begin{figure}[htbp]
  \centering
  \subfigure[]{\includegraphics[width=0.48\textwidth]{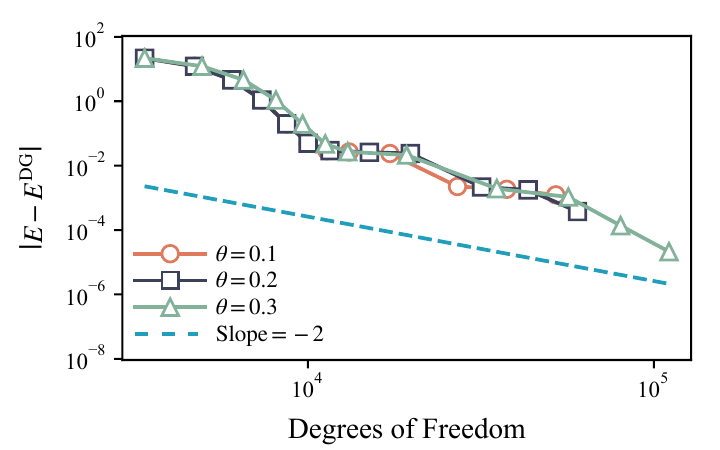}}\hfill
  \subfigure[]{\includegraphics[width=0.48\textwidth]{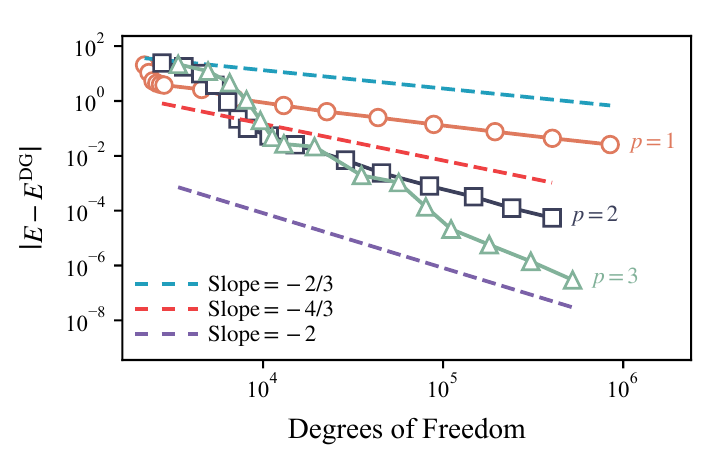}}
  \caption{(Example 3) Convergence of the absolute total energy error for methane: (a) $p=3$ with
  	$\theta=0.1,0.2,0.3$, and (b) $p=1,2,3$ with $\theta=0.3$.}
  \label{fig:ex4-energy}
\end{figure}

The mesh sections in Figures~\ref{fig:ex4-spatial} (a) and (b) show that refinement is concentrated near the carbon and hydrogen nuclei, with the finest cells around the carbon nucleus. The density isosurfaces in Figure~\ref{fig:ex4-spatial} (c) display a tetrahedral structure consistent with the expected molecular geometry.
To examine the influence of the marking parameter in \eqref{eq:dorfler},
Figure~\ref{fig:ex4-energy} (a) compares the cubic results for $\theta=0.1,0.2,0.3$. A larger $\theta$ marks more domains for refinement and adds more degrees of freedom per level. The three curves nearly overlap at comparable degrees of freedom, indicating that the convergence behavior is insensitive to $\theta$. For $\theta=0.3$, Figure~\ref{fig:ex4-energy} (b) shows that the absolute total energy error decays faster as the spline degree $p$ increases. On the finer meshes, the observed decay is comparable to the optimal convergence rate $N_{\rm KS}^{-2p/3}$, further demonstrating the effectiveness of our method.

\begin{figure}[htbp]
  \centering
  \subfigure[$p=1$]{\includegraphics[width=0.32\textwidth]{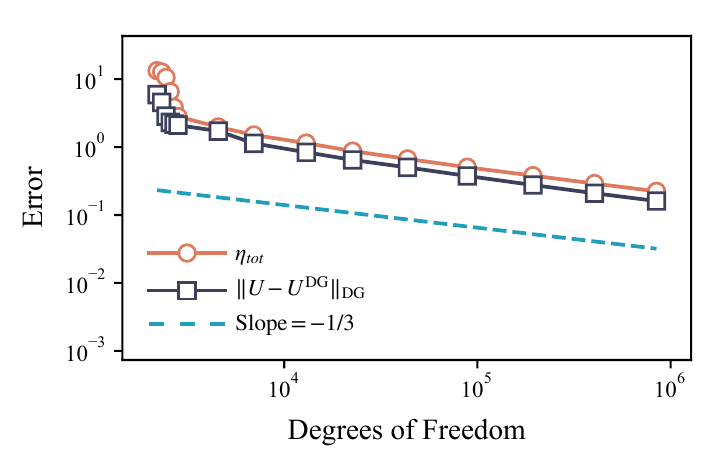}}\hfill
  \subfigure[$p=2$]{\includegraphics[width=0.32\textwidth]{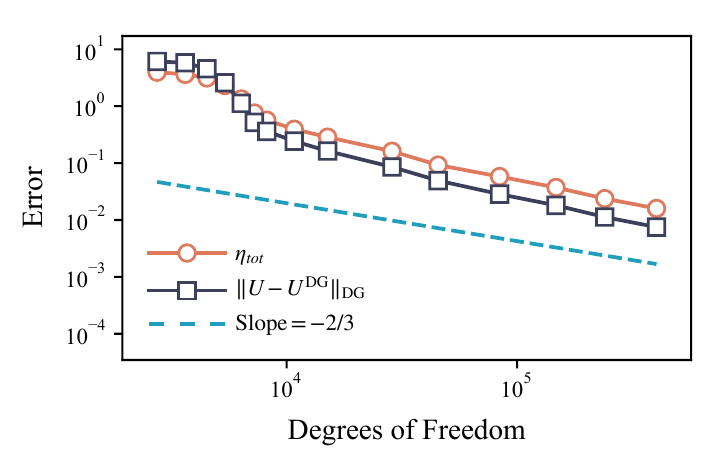}}\hfill
  \subfigure[$p=3$]{\includegraphics[width=0.32\textwidth]{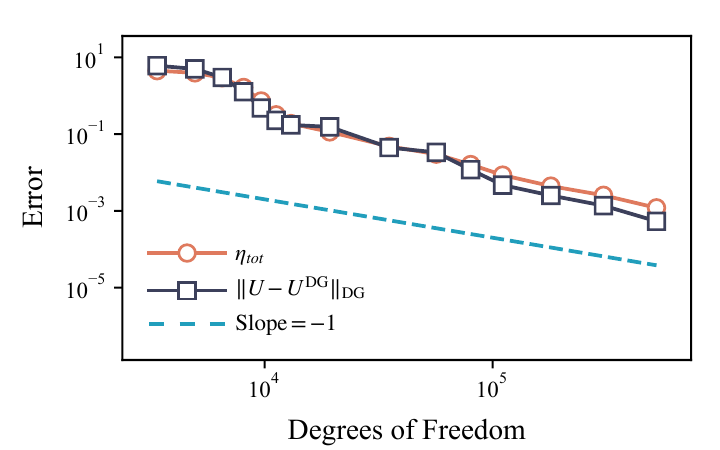}}
  \caption{(Example 3) Convergence of the residual estimator $\eta_{tot}$ and the DG error
  	$\|U-U^{\mathrm{DG}}\|_{\mathrm{DG}}
  	=\left(\sum_{j=1}^{5}
  	\|u_j-u_j^{\mathrm{DG}}\|_{\mathrm{DG}}^2\right)^{1/2}$.}
  \label{fig:ex4-estimator}
\end{figure}

The residual estimator in Figure~\ref{fig:ex4-estimator} closely tracks the occupied-space DG error for all three spline degrees, with the fine-mesh decay consistent with the optimal convergence rate $N_{\rm KS}^{-p/3}$. This agreement confirms the effectiveness of the estimator in guiding refinement for the occupied states.

\begin{figure}[htbp]
  \centering
  \subfigure[$p=1$]{\includegraphics[width=0.32\textwidth]{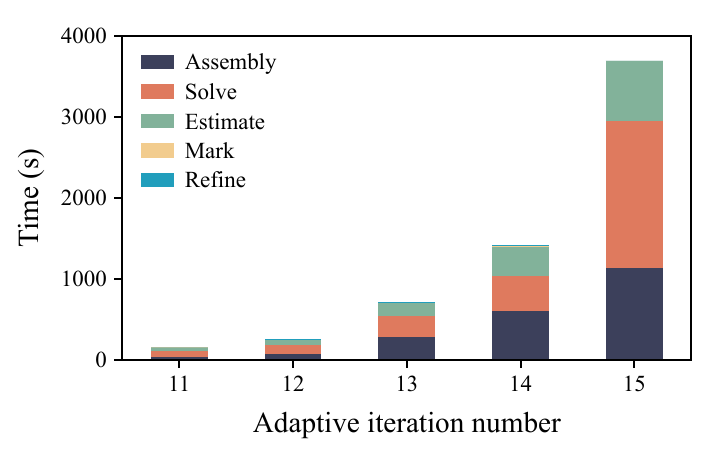}}\hfill
  \subfigure[$p=2$]{\includegraphics[width=0.32\textwidth]{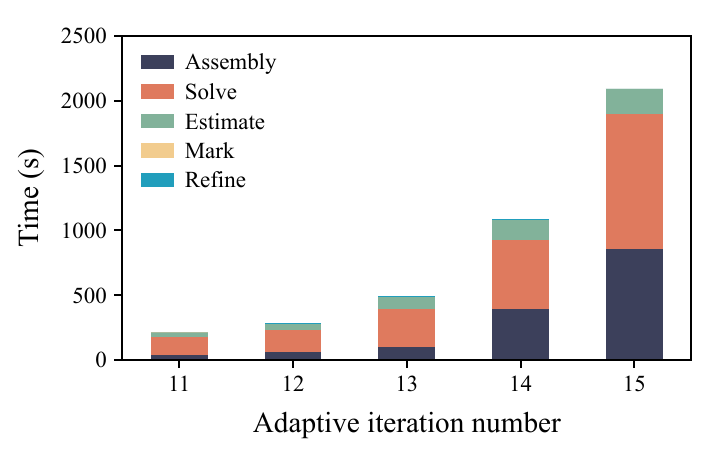}}\hfill
  \subfigure[$p=3$]{\includegraphics[width=0.32\textwidth]{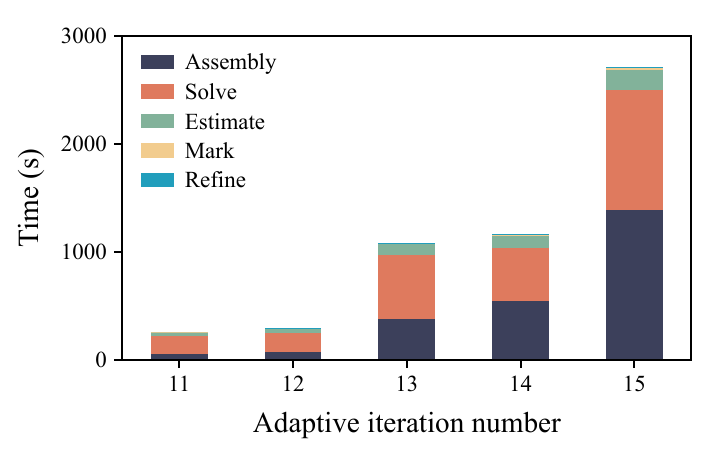}}
  \caption{(Example 3) Computational time for the five stages of the last five adaptive iterations.}
  \label{fig:ex4-time}
\end{figure}

Finally, Figure~\ref{fig:ex4-time} reports the cost distribution of our method. The total cost per iteration grows rapidly as the mesh is refined. For $p=2$ and $p=3$, eigenvalue computation and matrix assembly account for most of the cost, while the error estimation takes a larger share for $p=1$. Marking and refinement remain negligible throughout.

\vskip 0.5cm

\noindent{\bf Example 4 (Simulation of a benzene molecule).}
For a larger molecular system, we consider the Kohn-Sham problem~\eqref{eq:example3-problem} for a benzene molecule in the domain $\Omega=(-20,20)^3$. The $42$ electrons occupy $21$ doubly occupied orbitals, and the electron density is given by
\begin{equation*}
	\rho(\mathbf r)=2\sum_{j=1}^{21}|u_j(\mathbf r)|^2.
\end{equation*}
The external potential takes the form
\begin{equation*}
	V_{\rm ext}(\mathbf r)
	=-\sum_{a=1}^{6}\frac{6}{|\mathbf r-\mathbf R_a|}
	-\sum_{a=7}^{12}\frac{1}{|\mathbf r-\mathbf R_a|}.
\end{equation*}
The six carbon nuclei are arranged in a regular hexagon in the plane $z=0$ with positions
\begin{equation*}
	\mathbf R_a
	=d_{\rm CC}\Bigl(\cos\frac{(a-1)\pi}{3},\,
	\sin\frac{(a-1)\pi}{3},\,0\Bigr),
	\quad a=1,\ldots,6,
\end{equation*}
where $d_{\rm CC}=2.640$~bohr is the C-C bond length, and each hydrogen nucleus is placed radially at
\begin{equation*}
	\mathbf R_{a+6}
	=(d_{\rm CC}+d_{\rm CH})\Bigl(\cos\frac{(a-1)\pi}{3},\,
	\sin\frac{(a-1)\pi}{3},\,0\Bigr),
	\quad a=1,\ldots,6,
\end{equation*}
where $d_{\rm CH}=2.049$~bohr is the C-H bond length. The Hartree and exchange-correlation potentials are the same as in Example~2.

\begin{figure}[htbp]
  \centering
  \subfigure[]{\includegraphics[height=0.40\textwidth]{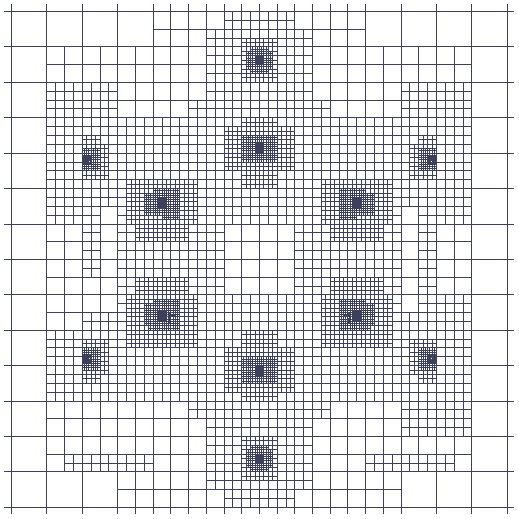}}\hfill
  \subfigure[]{\includegraphics[height=0.40\textwidth]{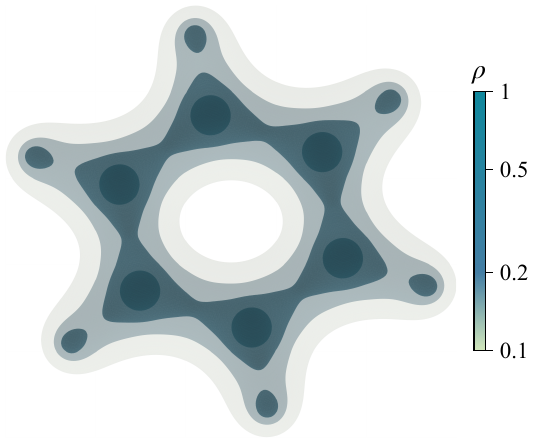}}\hfill
 \caption{(Example 4) 
(a) Adaptive mesh section at $z=0$ and
(b) total electron density isosurfaces.}
  \label{fig:benzene-mesh-results}
\end{figure}

\begin{figure}[htbp]
  \centering
  \includegraphics[width=0.6\textwidth]{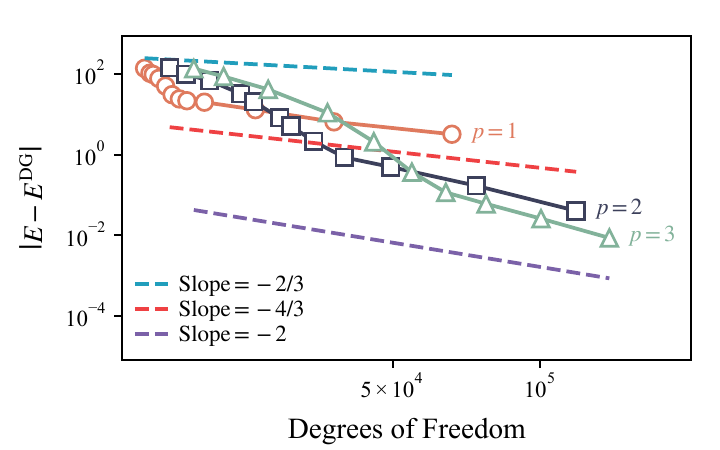}
  \caption{(Example 4) Convergence of the absolute total energy error.}
  \label{fig:benzene-results}
\end{figure}

Figure~\ref{fig:benzene-mesh-results} (a) shows that adaptive refinement concentrates cells near the carbon and hydrogen nuclei, while the density isosurfaces in panel~(b) reproduce the sixfold molecular arrangement with a connected distribution along the carbon ring. Figure~\ref{fig:benzene-results} further shows that higher-degree splines yield smaller total energy errors at comparable numbers of degrees of freedom. These results demonstrate the effectiveness of our method for larger molecular systems.

\section{Concluding remarks}
\label{sec:conclusions}

In this paper, we have developed an adaptive discontinuous Galerkin
isogeometric method (ADG-IGA) for full-potential Kohn-Sham calculations. 
Residual-based marking selects B-spline supports whose union defines the regions to be trimmed and replaced by finer patches. 
DG coupling accommodates the resulting nonmatching grids. 
The nested spaces allow exact orbital transfer by knot insertion to initialize the next eigensolve. 
The TI-SGS preconditioner exploits the patchwise structure to accelerate the eigensolver.
Numerical experiments from a single atom to benzene confirm the accuracy and efficiency of the method, especially for higher-degree splines.

The present DG framework is flexible with respect to the geometry and the local spline spaces. In particular, the B-spline patches can be replaced by NURBS patches on complex geometries. This extension and an a posteriori error analysis of the adaptive method will be investigated in future work. Another promising direction is a parallel implementation, since the interior systems of different patches can be solved independently.

\section*{Acknowledgments}

The authors were partially supported by the National Natural Science Foundation of China (No.~12301548). The authors thank support from the Interdisciplinary Intelligence Super Computer Center of Beijing Normal University at Zhuhai. B. Lai also acknowledges support from the Guangdong-Hong Kong-Macao Joint Laboratory for Mathematical Technology Research and Development, Beijing Normal University, Zhuhai 519087, China.

\appendix
\begingroup
\makeatletter
\renewcommand{\@seccntformat}[1]{\appendixname~\csname the#1\endcsname.\enspace}
\makeatother

\section{Matrix assembly}
\label{subsec:matrix-assembly}
In this appendix, we describe the matrix assembly for the discrete eigenvalue problem~\eqref{eq:discrete-eigenproblem}. Throughout, the notation $\hat{\cdot}$ marks quantities defined on the parameter domain. We assemble the matrices for the basis set $\{b_\beta\}_{\beta\in\mathcal J_0}$ in Section~\ref{subsec:patches}, with entries
\[
H_{\alpha\beta}=a^{\mathrm{DG}}(b_\beta,b_\alpha),
\qquad
M_{\alpha\beta}=(b_\beta,b_\alpha),
\qquad
\alpha,\beta\in\mathcal J_0.
\]
The discrete eigenvalue problem then takes the matrix form
\[
HX=MX\Lambda,
\]
where the columns of $X$ are the coefficient vectors of the eigenfunctions, and the diagonal matrix $\Lambda$ contains the corresponding eigenvalues. By~\eqref{eq:sipg-form}, the matrix $H$ decomposes as
\[
H=K+W+S_{\mathrm{DG}},
\]
where $K$, $W$ and $S_{\mathrm{DG}}$ collect the kinetic, potential and interface terms, respectively. 

We first consider a parameter cell
$\widehat Q=I_1\times I_2\times I_3\subset\widehat\Omega$
and the parameter coordinates
$\boldsymbol\xi=(\xi_1,\xi_2,\xi_3)\in\widehat Q$.
The Jacobian matrix of $G=(G_1,G_2,G_3)$ is defined by
\[
J(\boldsymbol\xi)
=
\begin{pmatrix}
\dfrac{\partial G_1}{\partial\xi_1}
&
\dfrac{\partial G_1}{\partial\xi_2}
&
\dfrac{\partial G_1}{\partial\xi_3}
\\[3mm]
\dfrac{\partial G_2}{\partial\xi_1}
&
\dfrac{\partial G_2}{\partial\xi_2}
&
\dfrac{\partial G_2}{\partial\xi_3}
\\[3mm]
\dfrac{\partial G_3}{\partial\xi_1}
&
\dfrac{\partial G_3}{\partial\xi_2}
&
\dfrac{\partial G_3}{\partial\xi_3}
\end{pmatrix}.
\]
The local mass matrix is given by
\[
\begin{aligned}
(M^Q)_{\alpha\beta}
=
\int_Q b_\alpha b_\beta\,\mathrm d\mathbf r
=
\int_{\widehat Q}
(b_\alpha\circ G)(b_\beta\circ G)\,|\det J|
\,\mathrm d\boldsymbol\xi
\approx
\Bigl[
B^{\mathsf T}
\operatorname{diag}
\bigl(w_q|\det J(\boldsymbol\xi_q)|\bigr)
B
\Bigr]_{\alpha\beta},
\end{aligned}
\]
where $\boldsymbol\xi_q$ and $w_q$ are the Gauss points and weights on $\widehat Q$, and $B_{q\beta}=(b_\beta\circ G)(\boldsymbol\xi_q)$ for the basis functions $b_\beta$ that are nonzero on $Q=G(\widehat Q)$.
Since $(\nabla b_\beta)\circ G=J^{-\mathsf T}\nabla_{\boldsymbol\xi}(b_\beta\circ G)$, the local kinetic matrix is given by
\[
\begin{aligned}
(K^Q)_{\alpha\beta}
&=
\frac12
\int_Q
\nabla b_\alpha\cdot\nabla b_\beta
\,\mathrm d\mathbf r
\\
&=
\frac12
\int_{\widehat Q}
\bigl(\nabla_{\boldsymbol\xi}(b_\alpha\circ G)\bigr)^{\mathsf T}
J^{-1}J^{-\mathsf T}
\nabla_{\boldsymbol\xi}(b_\beta\circ G)
\,|\det J|\,\mathrm d\boldsymbol\xi
\\
&\approx
\frac12
\Bigg[
\sum_{k,l=1}^{3}
\bigl(B^{(k)}\bigr)^{\mathsf T}
\operatorname{diag}
\Bigl(
w_q|\det J(\boldsymbol\xi_q)|
\bigl[
J(\boldsymbol\xi_q)^{-1}
J(\boldsymbol\xi_q)^{-\mathsf T}
\bigr]_{kl}
\Bigr)
B^{(l)}
\Bigg]_{\alpha\beta},
\end{aligned}
\]
where $\bigl(B^{(k)}\bigr)_{q\beta}=\partial_{\xi_k}(b_\beta\circ G)(\boldsymbol\xi_q)$ for $k=1,2,3$.

The potential term needs more care, since standard Gauss quadrature loses accuracy near the nuclear singularities. Let $\mathcal A_Q=\{a:\mathbf R_a\in\overline Q\}$ denote the nuclei in~$\overline Q$. On~$Q$, we write
\[
V(\mathbf r)
=
V_{\mathrm{reg}}(\mathbf r)
-\sum_{a\in\mathcal A_Q}\frac{Z_a}{|\mathbf r-\mathbf R_a|},
\]
where $V_{\mathrm{reg}}$ is bounded on~$Q$. The local potential matrix then decomposes as
\[
W^Q
=
W_{\mathrm{reg}}^Q
+\sum_{a\in\mathcal A_Q}\sum_{\widehat T}C_{a,\widehat T},
\]
where $W_{\mathrm{reg}}^Q$ is the contribution of $V_{\mathrm{reg}}$ and $C_{a,\widehat T}$ is the Coulomb contribution of the nucleus~$a$ on a tetrahedron~$\widehat T$ defined below. The first part is computed in the same way as the mass matrix 
\[
(W_{\mathrm{reg}}^Q)_{\alpha\beta}
=
\int_Q V_{\mathrm{reg}}\,b_\alpha b_\beta\,\mathrm d\mathbf r
\approx
\Bigl[
B^{\mathsf T}
\operatorname{diag}
\bigl(
w_q|\det J(\boldsymbol\xi_q)|\,
V_{\mathrm{reg}}\bigl(G(\boldsymbol\xi_q)\bigr)
\bigr)
B
\Bigr]_{\alpha\beta}.
\]
For a nucleus $a\in\mathcal A_Q$, we subdivide $\widehat Q$ into tetrahedra with the common vertex $\widehat{\mathbf R}_a=G^{-1}(\mathbf R_a)$. We write the other three vertices of such a tetrahedron $\widehat T$ as $\widehat{\mathbf R}_a+\mathbf v_k$, $k=1,2,3$. The Duffy transformation~\cite{duffy1982quadrature} maps $(0,1)^3$ onto $\widehat T$ by
\[
\Psi(\boldsymbol\zeta)
=
\widehat{\mathbf R}_a
+
\zeta_1\bigl[
(1-\zeta_2)\mathbf v_1
+\zeta_2(1-\zeta_3)\mathbf v_2
+\zeta_2\zeta_3\mathbf v_3
\bigr],
\qquad
\boldsymbol\zeta=(\zeta_1,\zeta_2,\zeta_3)\in(0,1)^3.
\]
Its Jacobian determinant is $\zeta_1^2\zeta_2\det(\mathbf v_1,\mathbf v_2,\mathbf v_3)$. Since the distance to the nucleus is of order~$\zeta_1$, the factor $\zeta_1^2$ cancels the singularity $|\mathbf r-\mathbf R_a|^{-1}$. The Coulomb contribution is therefore computed with standard Gauss quadrature as
\[
\begin{aligned}
(C_{a,\widehat T})_{\alpha\beta}
&=
-Z_a\int_{G(\widehat T)}
\frac{b_\alpha b_\beta}{|\mathbf r-\mathbf R_a|}
\,\mathrm d\mathbf r
\\
&=
-Z_a|\det(\mathbf v_1,\mathbf v_2,\mathbf v_3)|
\int_{(0,1)^3}
\frac{\zeta_1^2\zeta_2\,|\det J(\Psi)|}{|G(\Psi)-\mathbf R_a|}
\,(b_\alpha b_\beta)\circ G\circ\Psi
\,\mathrm d\boldsymbol\zeta
\\
&\approx
-Z_a|\det(\mathbf v_1,\mathbf v_2,\mathbf v_3)|
\sum_q w_q
\frac{\zeta_{q,1}^2\zeta_{q,2}\,|\det J(\Psi(\boldsymbol\zeta_q))|}{|G(\Psi(\boldsymbol\zeta_q))-\mathbf R_a|}
\,\bigl((b_\alpha b_\beta)\circ G\circ\Psi\bigr)(\boldsymbol\zeta_q),
\end{aligned}
\]
where $\boldsymbol\zeta_q=(\zeta_{q,1},\zeta_{q,2},\zeta_{q,3})$ and $w_q$ are the Gauss points and weights on $(0,1)^3$. Summing these contributions over $a\in\mathcal A_Q$ and over the tetrahedra completes the local potential matrix~$W^Q$.

We now turn to an interface $F\in\mathcal F_I$ with $\widehat F=G^{-1}(F)$. The local interface matrix is given by
\[
\begin{aligned}
(S_{\mathrm{DG}}^F)_{\alpha\beta}
=
\int_F f_{\alpha\beta}\,\mathrm ds
=
\int_{\widehat F}
f_{\alpha\beta}\bigl(G(\boldsymbol\xi)\bigr)\,
g_F(\boldsymbol\xi)
\,\mathrm d\widehat s
\approx
\sum_q w_q\,
f_{\alpha\beta}\bigl(G(\boldsymbol\xi_q)\bigr)\,
g_F(\boldsymbol\xi_q),
\end{aligned}
\]
where $\boldsymbol\xi_q$ and $w_q$ now denote the Gauss points and weights on these intersections,
\[
f_{\alpha\beta}
=
-\frac12\{\nabla b_\beta\}\cdot[b_\alpha]
-\frac12\{\nabla b_\alpha\}\cdot[b_\beta]
+\sigma_F[b_\beta]\cdot[b_\alpha],
\]
and $g_F=|\det J|\,|J^{-\mathsf T}\widehat{\mathbf n}|$ with a unit normal $\widehat{\mathbf n}$ to~$\widehat F$.

Finally, the global matrices are obtained by summing the local contributions over all cells and interfaces. Since the supports of basis functions from different patches overlap only on interfaces, $M$, $K$ and~$W$ are block diagonal with one block per patch, while $S_{\mathrm{DG}}$ couples different patches. At each new adaptive level, the contributions of unchanged cells and interfaces to $M$, $K$ and $S_{\mathrm{DG}}$ are reused. Only the child patches and the new interfaces need fresh assembly.

\section{Coefficient transfer}
\label{app:coefficient-transfer}

In this appendix, we describe the transfer of expansion coefficients from level~$\ell$ to the refined basis at level~$\ell+1$, which provides a suitable initial guess for the nonlinear Kohn-Sham iteration. By Proposition~\ref{prop:nestedness}, any $f\in V_h^\ell$ can be represented exactly in the basis of~$V_h^{\ell+1}$. In one dimension, inserting a knot $\zeta\in[\xi_k,\xi_{k+1})$ updates the B-spline
coefficients by
\begin{equation}
\label{eq:knot-insertion-transfer}
c_i^+
=
\begin{cases}
c_i,
& i\le k-p,
\\[1mm]
\dfrac{\zeta-\xi_i}{\xi_{i+p}-\xi_i}\,c_i
+
\dfrac{\xi_{i+p}-\zeta}{\xi_{i+p}-\xi_i}\,c_{i-1},
& k-p<i\le k,
\\[2mm]
c_{i-1},
& i>k.
\end{cases}
\end{equation}

The three-dimensional transfer is obtained by applying
this formula direction by direction.
We write $X^\ell$ in blocks $X_i^\ell$, $i=1,\ldots,N^\ell$, where $X_i^\ell$ contains the coefficients on the parent patch~$\Omega_i^\ell$. On the retained region and on the $\nu$th child patch, the transferred coefficients are
\[
E_i^{\mathrm r}X_i^\ell
\qquad\text{and}\qquad
R_{i,\nu}X_i^\ell,
\quad \nu=1,\ldots,m_i^\ell,
\]
respectively. Here $E_i^{\mathrm r}$ selects the coefficients of the basis functions that remain nonzero in the retained region. Since the child space is a tensor product space, $R_{i,\nu}$ is the tensor product of the univariate transfer matrices
\[
R_{i,\nu}=R_1^{(i,\nu)}\otimes R_2^{(i,\nu)}\otimes R_3^{(i,\nu)}.
\]
Here $R_s^{(i,\nu)}$ is obtained by inserting the child knots into the parent knot vector with~\eqref{eq:knot-insertion-transfer} and keeping only the coefficients of the B-splines inside the child box. The coefficients at level~$\ell+1$ are then given by the exact transfer matrix~$R^\ell$,
\[
\widetilde X^{\ell+1}
=
\underbrace{
\begin{bmatrix}
A_1^\ell & & & O\\
& A_2^\ell & &\\
& & \ddots &\\
O & & & A_{N^\ell}^\ell
\end{bmatrix}
}_{R^\ell}
\begin{bmatrix}
X_1^\ell\\
X_2^\ell\\
\vdots\\
X_{N^\ell}^\ell
\end{bmatrix},
\qquad 
\text{with }
A_i^\ell =
\begin{bmatrix}
E_i^{\mathrm r}\\
R_{i,1}\\
\vdots\\
R_{i,m_i^\ell}
\end{bmatrix}.
\]
For an unrefined patch, we have $m_i^\ell=0$ and $E_i^{\mathrm r}=I$. If a patch is replaced entirely, the retained region is empty and $E_i^{\mathrm r}$ is omitted. After orthonormalization with respect to the mass matrix $M^{\ell+1}$, the initial guess at level~$\ell+1$ is
\begin{equation}
\label{eq:initial-vectors}
X_0^{\ell+1}
=
\widetilde X^{\ell+1}
\left[
(\widetilde X^{\ell+1})^{\mathsf T}
M^{\ell+1}
\widetilde X^{\ell+1}
\right]^{-1/2}.
\end{equation}

Since the transfer is exact, $X_0^{\ell+1}$ spans the same subspace as the level-$\ell$ eigenfunctions, expressed in the refined basis. Refinement mainly changes the eigenfunctions near the marked regions, so this initial guess is already close to the eigenfunctions at level~$\ell+1$. The eigensolver then starts near the solution, which reduces the number of iterations at each new level. The transfer itself is cheap, since it only applies knot insertion on each patch.

\endgroup

\bibliographystyle{plain}
\begingroup
\hypersetup{urlcolor=black}
\bibliography{ref}
\endgroup

\end{document}

%% file: notations.tex
\usepackage[bbgreekl]{mathbbol}
\usepackage{mathrsfs}
\usepackage{graphicx}
\usepackage{amsmath}
\usepackage{amsfonts}
\usepackage{amssymb}
\usepackage{amsthm}
\usepackage{color}
\usepackage{cancel}
\usepackage{subfigure}
\usepackage{appendix}
\usepackage{bm}
\usepackage{comment}
\usepackage{epstopdf}
\usepackage{multirow}
\usepackage{colortbl}
\usepackage{tikz}
\usepackage{booktabs}
\usepackage{url}
\usepackage{float}
\usepackage[colorlinks,linkcolor=blue,anchorcolor=green,citecolor=blue]{hyperref}
\usepackage{algorithm}
\usepackage{algpseudocode}
\newtheorem{remark}{Remark}[section]
\newtheorem{proposition}{Proposition}[section]

\numberwithin{equation}{section}
\numberwithin{figure}{section}
\numberwithin{table}{section}
\numberwithin{algorithm}{section}

\newcommand{\bvec}[1]{\mathbf{#1}}

\newcommand{\vr}{\bvec{r}}

\newcommand{\node}{\mathrm{\Xi}}